\documentclass[11pt]
{amsart}
\usepackage{amssymb,amsmath,amsthm,amsfonts,amsopn,url,color,
mathtools,microtype,MnSymbol,
mathrsfs, tikz, tikz-cd}
\usepackage[pagebackref]
{hyperref}
\usepackage{scalerel}
\usepackage{stackengine,wasysym}
\usepackage[shortlabels]{enumitem}
\usepackage{geometry}

\usepackage[normalem]{ulem}
\usepackage[all]{xy}
\input xy
\xyoption{all}
\usepackage{amscd}
\usepackage{soul}

\theoremstyle{plain}
\newtheorem{thm}{Theorem}[section]

\newtheorem{prop}[thm]{Proposition}
\newtheorem{lemma}[thm]{Lemma}
\newtheorem{cor}[thm]{Corollary}

\theoremstyle{definition}
\newtheorem{defn}[thm]{Definition}
\newtheorem*{defn*}{Definition}
\newtheorem*{question*}{Question}

\newtheorem{example}[thm]{Example}
\newtheorem*{example*}{Example}
\newtheorem{rem}[thm]{Remark}
\newtheorem*{rem*}{Remark}
\newtheorem{construction}[thm]{Construction}
\newtheorem{nota}[thm]{Notation}
\newtheorem*{nota*}{Notation}

\newcommand{\field}[1]{\mathbb{#1}}
\newcommand{\N}{\field{N}}
\newcommand{\Z}{\field{Z}}

\newcommand{\ideal}[1]{\mathfrak{#1}}
\newcommand{\m}{\ideal{m}}

\newcommand{\p}{\ideal{p}}

\newcommand{\be}{\begin{enumerate}}
\newcommand{\ee}{\end{enumerate}}

\newcommand{\li}
 {\leftfootline}

\newcommand{\cL}{\mathcal{L}}

\renewcommand{\phi}{\varphi}

\DeclareMathOperator{\chr}{char}

\let\int\relax
\DeclareMathOperator{\int}{i}

\author{Neil Epstein}
\address{Department of Mathematical Sciences \\ George Mason University \\ Fairfax, VA  22030\\
USA}
\email{nepstei2@gmu.edu}

\author{Lorenzo Guerrieri}
\address{Instytut Matematyki \\
Jagiellonian University \\
30-348 Krak\'ow \\ Poland}
\email{lorenzo.guerrieri@uj.edu.pl}
\thanks{Lorenzo Guerrieri is supported by the grant OPUS 28 NCN-2024/55/B/ST1/01437 - The structure of perfect ideals and linkage.}

\subjclass[2020]{Primary 13F20, 13B22; Secondary 13A02, 13A18, 13G05, 11D68}

\keywords{reciprocal complement, Egyptian fractions, homogeneous polynomials, polynomial rings, integral closure, factroid}

\title{The homogeneous and linear reciprocal complements of $K[x,y]$ }

\date{December 6, 2026}
\begin{document}
\maketitle

\begin{abstract}
Let $D=K[x,y]$, where $K$ is an infinite field. Let $H$ be the nonzero homogeneous elements and $\cL$ the nonzero scalar multiples of products of homogeneous linear forms in $D$.  For a multiplicative set $W$, $R_W(D)$ is the subring of $K(x,y)$ generated by $\{\frac 1w \mid w\in W\}$. When $W=D\setminus \{0\}$, we just write $R(D)$.  For $f,g \in D$ with $g$ homogeneous, we characterize membership of $f/g$ in $R(D)$, $\overline{R(D)}$, $R_\cL(D)$, $R_H(D)$, and $\overline{R_H(D)}$. In some cases, we can drop the assumption that $K$ is infinite.
\end{abstract}

\section{Introduction}
The \emph{reciprocal complement} of an integral domain $D$ is the set of all finite sums $\sum_{i=1}^n \frac 1 {f_i}$, $f_i \in D\setminus \{0\} =: D^\circ$.  This is always a subring of the fraction field, and has some surprising properties.  See \cite{nmeGu-recompsurvey} for an introduction to this topic. (See also \cite{GLO-Egypt, nme-Edom, nme-Emult, nme-Euclidean, Gu-recomp, Spi-recocurve,Spi-recosurf}.) 
As first noted in \cite{nme-Emult}, the above is also true if one restricts the elements $f_i$ in these sums to be elements of a  multiplicatively closed set $W \subset D$, with $0\notin W$ and $-1, 1\in W$.  Indeed, for this one does not even need $D$ to be an integral domain. The resulting ring is a subring of $W^{-1}D$.  The non-domain case was the focus of \cite{nme-Emult}, but here we take a different approach.  In this paper, $D = K[x,y]$, the polynomial ring in two variables, where $K$ is a field.  (When we want a different integral domain, we will use the notation $T$.)  With Alan Loper, we showed in \cite{nmeGuLo-poly} that $R(D)$ is very oddly behaved.  It is local of Krull dimension 2, but it is non-Noetherian and not integrally closed, has huge pseudoradical, and has the property that any nonzero element is in all but finitely many prime ideals of the ring. By contrast, $R(K[x])$ is completely understood \cite{nme-Euclidean, nme-ratfuns}, both in its structure (as the DVR $K[x^{-1}]_{(x^{-1})}$) and in its elements ($f/g \in R(K[x])$ if and only if $\deg f \leq \deg g$).

In this paper, we characterize those rational functions $f/g$ that are in $R(D)$ or $\overline{R(D)}$, provided $g$ is a homogeneous polynomial and $K$ is an infinite field.  This was a motivating question because earlier work indicated that it would be difficult.  We still lack a terminating algorithm for determining whether $f/g$ is in $R(D)$ or $\overline{R(D)}$ for general polynomials $f,g$; see \cite[Example 7.13]{Elnme-factroids}.  To investigate the case where $g$ is homogeneous, we investigate the subrings $R_W(D)$, where $W = H$ (the nonzero homogeneous polynomials), or $W=\cL$ (the linear forms and products thereof).  Fortunately, the sets $H$ and $\cL$ are well-understood. Indeed, there is an (almost) one-to-one correspondence between homogeneous polynomials in $x$ and $y$ over $K$, and not necessarily homogeneous polynomials in \emph{one} variable over $K$, via the usual processes of  homogenization and dehomogenization.  It follows, for example, that $H= \cL$ if and only if $K$ is algebraically closed, since that is the case where any homogeneous polynomial in two variables decomposes into a product of linear forms.

In a related paper, \cite{nmeGu-Wrecstructure}, we will investigate the structure of reciprocal complements of integral domains $T$ with respect to various sorts of multiplicative sets $W$, with a special emphasis on the increasingly focused settings of $T$ being $\Z$-graded or $\N$-graded, or $T = K[x_1, \ldots, x_n]$ (where $n\geq 2$, as in the $n=1$ case $R_\cL(K[x]) = R_H(K[x]) = K[x^{-1}]$), or $T=D$. In the latter cases, we likewise focus on the multiplicative sets $W=H$ or $\cL$.  We have chosen in the current paper to concentrate primarily on the \emph{elements} of $R_\cL(D)$ and $R_H(D)$ where $D=K[x,y]$, as this already reveals rich complexity and interest and yields information on the original reciprocal complement $R(D)$ and its integral closure.  In particular, given a homogeneous polynomial $g$ and a (homogeneous) polynomial $f$, we are interested in positive and negative criteria for membership of $f/g$ in each of the rings $R_H(D)$, $\overline{R_H(D)}$,  $R_\cL(D)$, $R(D)$, and $\overline{R(D)}$ (where $\overline{A}$ denotes the integral closure of an integral domain $A$ in its fraction field).

In \S\ref{sec:lin}, we primarily focus on the multiplicative set  $\cL$.  We show in Corollary~\ref{cor:Whomogeneous} that $R_\cL(D)$ is well-characterized by factroid containment.  The main theorem of this section is Theorem~\ref{thm:normality}, where we exhibit $R_\cL(K[x,y])$ as a particular intersection of DVRs and hence show it to be completely integrally closed.

In \S\ref{sec:valuations}, we introduce a key tool used in the rest of the paper. Namely, in Construction~\ref{construction1} we introduce for each homogeneous irreducible $g\in D$ a \emph{valuation} $v_g$ that will be useful for analyzing fractions $f/g$ with regard to membership in $R_\cL(D)$, $R_H(D)$,  $\overline{R_H(D)}$. In particular, the field $K(g)$ is contained in the valuation ring of $v_g$; see Theorem~\ref{thm:irrhom}.

In \S\ref{sec:RHclosure}, we characterize which fractions $f/g$, for $f,g$ homogeneous, are in the integral closure of $R_H(D)$. For this we determine a \emph{threshold degree} $\delta(g)$ (see Notation~\ref{not:delta}) associated to any homogeneous polynomial $g$, and show that when $(f,g)=1$, $f/g \in \overline{R_H(D)}$ if and only if $\deg f \leq \delta(g)$ (see Theorem~\ref{thm:homfact}).  This then leads to a description of which $f/g$ are in $\overline{R_H(D)}$, or equivalently in $\overline{R(D)}$, for homogeneous $g$, even when $f$ is not homogeneous; see for example Corollary~\ref{cor:intersectionR_H1}. An algorithmic procedure to determine membership in $\overline{R_H(D)}$ is described in Remark \ref{rem:algorithm}. We also obtain the structural result (Corollary~\ref{cor:intersectionR_H2}) that the integral closure of $R_H(D)$ is \emph{completely} integrally closed. 

In \S\ref{sec:RH}, we \emph{add the assumption that $K$ is infinite} and give more fine-tuned criteria for when $f/g \in R_H(D)$ versus $f/g \in \overline{R_H(D)} \setminus R_H(D)$.  In Theorem~\ref{thm:criteriondelta} we give a criterion for finding homogeneous $f,g$ such that $\deg(f)=\delta(g)$ and $f/g \in \overline{R_H(D)} \setminus R_H(D)$.  Of course this does not happen when $K$ is algebraically closed.  Indeed, we show $K$ is algebraically closed \emph{if and only if} $R_H(D)$ is integrally closed; see Corollary~\ref{cor:intclosediffalgclosed}. The threshold degree is dispositive here, as we show in Theorem~\ref{thm:membership1} that when $g$ is homogeneous and $\deg f < \delta(g)$, we always have $\frac fg \in R_H(D)$. An algorithmic procedure to determine membership in $R_H(D)$ is described in Remark \ref{rem:algoritmH}.  This leads to the interesting result (Corollary~\ref{cor:R(D)homogeneous}) that those rational functions $\frac fg$ (where $f,g$ are coprime polynomials) that are in $R_H(D)$ are precisely those in $R(D)$ such that $g$ is homogeneous.

On the other hand, \S\ref{sec:RHfinitefield} is dedicated to showing that Theorem~\ref{thm:membership1} absolutely requires the field $K$ to be infinite.  Indeed, Corollary~\ref{cor:thresholdfails} says that for \emph{any} finite field $K$, there exist homogeneous polynomials $f,g \in D=K[x,y]$ with  $\deg f < \delta(g)$ and $f/g \notin R_H(D)$.

\section{The reciprocal complement of the linear forms of $K[x,y]$}\label{sec:lin}

For an integral domain $D$ and a multiplicatively closed subset $W \subseteq D$, we define the \it $W$-reciprocal complement of $D$ \rm as the ring $R_W(D)$ generated by all the elements $\frac{1}{w}$ for $w \in W$. In case $W=D^{\circ}$, $R_W(D)=R(D)$ is the classical reciprocal complement of $D$. We notice immediately the containment $$ R_W(D) \subseteq R(D) \cap W^{-1}D.  $$
We observe that:

 \begin{lemma}
\label{lemw1}
Suppose that $D$ is a UFD and $W$ is saturated.
  Let $\frac{a}{b} \in W^{-1}D$ with $a,b \in D$ coprime elements. Then $b \in W$. In particular, if $\frac{a}{b} \in R_W(D)$ or $\frac{a}{b} \in \overline{R_W(D)}$, then $b \in W$.
\end{lemma}

\begin{proof}
For the first statement, since $\frac a b \in W^{-1}D$, we may write $\frac a b = \frac c d$ for some $d\in W$.  Then $ad = bc$, so $b \mid ad$, but since $a,b$ are coprime and $D$ is a UFD, it follows that $b \mid d$.  Since $d \in W$ and $W$ is saturated, it follows that $b \in W$.

For the second statement, since $W^{-1}D$ is integrally closed, we have $R_W(D) \subseteq \overline{R_W(D)} \subseteq \overline{W^{-1}D} = W^{-1}D$.
\end{proof}

\begin{rem}
\label{remw1}
When $a=1$, the first statement of Lemma~\ref{lemw1} holds even when $D$ is not factorial, since in the proof, we get $d=bc$. This shows that, if $W$ is saturated, the reciprocal of an element $b \in D$ is in $ R_W(D) $ if and only if $b \in W$.
\end{rem}

Let $D=K[x,y]$ be a polynomial ring in two variables over a field.
The main goal of this paper is to characterize the rational functions $\frac f g \in R(D)$ where $f,g \in D$ and $g$ is homogeneous.
In this study, we will make use of the reciprocal complements of some multiplicatively closed sets generated by homogeneous polynomials.

We denote the saturated multiplicatively closed set of all the homogeneous polynomials in $D$ by $H$.
The set $H$ contains the saturated  multiplicatively closed set generated by all the linear forms,  which we denote by $\mathcal{L}$. It is well-known that $H=\mathcal{L}$ if and only if $K$ is algebraically closed.

In this section, we fix $D=K[x,y]$ and describe all the rational functions $\frac f g \in R(D)$ such that $g \in \mathcal{L}$ is a product of linear forms.  
We will show that these are exactly the elements of the subring $R_{\mathcal{L}}(D)$.
In the next sections, we will consider the same problem for the set $H$ in the case where $K$ is not algebraically closed. \\

We need to recall the definition and main properties of factroids \cite{Elnme-factroids}.

A \it factroid \rm $F$ of a commutative ring $A$ is an additive subgroup closed under factors, that is: if $0\neq ab \in F$ for $a,b \in A$, then $a,b \in F$. For $T=K[x_1, \ldots, x_n]$, factroids are also $K$-vector subspaces containing $K$.

For $g \in T^{\circ}$, we denote by $[g]_T$ the principal factroid generated by $g$, that is, the smallest factroid containing $g$. The regular factroid of $T$ generated by $g$ is $G(g)=\{ f \in T \, : \, \frac f g \in R(T) \}$. For any overring $A$ of $R(T)$, we can define the factroid 
$G_A(g)=\{ f \in T \, : \, \frac f g \in A \}$, and we have the inclusion $G(g) \subseteq G_A(g)$.

In general, we use the notation $\langle f_1, \ldots, f_c \rangle_K$ to denote the $K$-vector space spanned by the elements $f_1, \ldots, f_c \in T$.
For a polynomial $g \in T$, we define $F(g)$ as the $K$-vector subspace of $T$ generated by all the factors of $g$ in $T$. This space is not in general a factroid.

We can also write canonically $T=\bigoplus_{i=0}^{\infty} T_i$ as a standard graded ring.

For every nonzero $g \in T$, we obtain the following inclusions of (finite-dimensional) $K$-vector spaces
$$ \langle 1,g \rangle_K \subseteq F(g) \subseteq [g]_T \subseteq G(g) \subseteq G_{\overline{R(T)}}(g) \subseteq \bigoplus_{i=0}^{\deg(g)} T_i,  $$ where the non-trivial inclusions are explained in \cite{nmeGu-recompsurvey}, immediately after Definition 3.3.1. \\

The next lemma records simple properties of the set $F(g)$.

\begin{lemma}
\label{spaceF}
 Let $T=K[x_1, \ldots, x_t]$ and pick $a,b,c,d \in T$. If $a \in F(b)$ and $c \in F(d)$, then $ac \in F(bd)$.
 In particular, if $a \in F(b)$, then:
 \begin{enumerate}
 \item[(i)] $a \in F(bc)$ for every $c \in T$.
 \item[(ii)] $ac \in F(bc)$ for every $c \in T$.
 \item[(iii)] $a^s \in F(b^s)$ for every $s \geq 1$.
 \end{enumerate}
\end{lemma}

\begin{proof}
Write $a = \sum_{i=1}^n u_i b_i$, $c = \sum_{j=1}^m v_j d_j$ where $u_i,v_j \in K$, and $b_i$, $d_j$ are factors of $b$ and $d$ respectively. Then $ac$ is a finite sum with coefficients in $K$ of elements of the form $b_id_j$, that are factors of $bd$. Hence $ac \in F(bd)$.
\end{proof}

\begin{rem}
    \label{rem:F(g)}
    It is easy to observe that if $W \subseteq D$ is a saturated multiplicatively closed set, $g \in W$ and $ f \in F(g)$, then $\frac f g \in R_W(D)$. Indeed, we can write $f = \sum_{i=1}^c u_i f_i$ with $u_i \in K^{\times}$ and $f_i$ a factor of $g$. It follows that $$ \frac{f}{g} =  \sum_{i=1}^c \frac{1}{u_i^{-1}\frac{g}{f_i}} $$ and, 
since $W$ is saturated, $\frac{g}{f_i} \in W$ for every $i$, and clearly also $K^\times \subseteq W$. Hence $\frac f g \in  R_W(D).$
\end{rem}

Our goal is now to understand which elements of the form $\frac fg$, with $f,g \in D=K[x,y]$, are in the ring $R_{W}(D)$, with $W \subseteq \mathcal{L}$. We will see that these are exactly the elements $\frac fg $ such that $g$ is a product of linear forms and $f \in F(g)$. To obtain this result, we need to introduce a family of valuation overrings of $R(D)$ associated to linear forms.

We recall \cite[Proposition 2.7(1)]{Gu-recomp} that for every nonzero element $f \in D$, there exists a unique prime ideal of $R(D)$, called $\p_f$, maximal with respect to the property of excluding the element $\frac 1 f$.

 \begin{construction}
 \label{rem:valuations}
Let $D=K[x,y]$. For $a,b$ non-negative integers, we can define a monomial valuation on $K(x,y)$, by setting $v(x)=-a$, $v(y)=-b$, $v(u)=0$ for $u \in K^{\times}$, and $v(\sum_{i,j} u_{ij} x^iy^j)$ as the minimal value of its nonzero monomials $ u_{ij} x^iy^j $. The corresponding valuation ring is clearly an overring of $R(D)$, since every polynomial in $D$ takes non-positive value. 

Choosing $v(x)=0$, $v(y)=-1$, we obtain the DVR
$$ V_x:= K(x)[y^{-1}]_{(y^{-1})} = \left \lbrace \frac{f}{g} \, : \, f,g \in D, \, \deg_{y}(f) \leq \deg_{y}(g) \right \rbrace, $$ where $\deg_y$ denotes the degree of a polynomial only with respect to the variable $y$. An analogous overring $V_y$ is obtained switching the roles of $x$ and $y$.
In \cite[Section 4]{nmeGuLo-poly}, \cite[Corollary 2.6]{Gu-recomp}, it has been proved that $V_x = R(D[x^{-1}])= R(D)_{\p_x}$ and analogously $V_y = R(D)_{\p_y}$.

More generally, if $\ell$ is any linear form in $D$ (that we may assume is not proportional to $y$), we can define the valuation ring $$ V_{\ell}= R(D)_{\p_{\ell}} = K(\ell)[y^{-1}]_{(y^{-1})}$$ via the monomial valuation defined by $v(\ell)=0$, $v(y)=-1$. 
Note that this definition does not depend on $y$. Since every other linear form $\ell'$, coprime with $\ell$, is a $K$-linear combination of $\ell$ and $y$ (with nonzero coefficient next to $y$), $v(\ell')=-1$ as well. 

Denote by $v_{\ell}$ the valuation associated to the ring $V_{\ell}$.
\end{construction}

\begin{defn}
\label{def:A}
Let $\mathcal{L}^*$ be the set of all linear forms of $D=K[x,y]$. Set $$\mathcal{A}:= \bigcap_{\ell \in \mathcal{L}^*} V_{\ell}.$$
\end{defn}

\begin{rem}
 \label{rem:valuations2}
Since every $V_{\ell}$ is a valuation overring of $R(D)$, we obtain $\overline{R(D)} \subseteq \mathcal{A}$. Therefore, for every nonzero $g \in D$, we have $$ F(g) \subseteq G(g) \subseteq G_{\overline{R(D)}}(g) \subseteq G_{\mathcal{A}}(g).$$
If $\ell$ is a linear form, we claim that $ G_{\mathcal{A}}(\ell) = F(\ell)= \langle 1,\ell \rangle_K$.
Indeed, without loss of generality, set $\ell=x$ to get that, if $f \in G_{\mathcal{A}}(x)$, then $\frac f x \in \mathcal{A} \subseteq V_x \cap V_y$, hence $\deg_x(f) \leq \deg_x(x)=1$ and $\deg_y(f) \leq \deg_y(x)=0$. Thus, $f \in K[x]$ and has degree at most one.
\end{rem}

\begin{lemma}
\label{linearforms}
Let $D=K[x,y]$ and let $\ell_1, \ldots, \ell_t \in D$ be distinct linear forms defined as $\ell_i= x + u_iy$ with $u_i \in K^{\times}$.
Let $e_1, \ldots, e_t$ be positive integers and set $e:= \sum_{i=1}^t e_i$. Let $a \geq 1$ be another integer. The following conditions are equivalent:
\begin{enumerate}
\item[(1)] $y^e \in F(x^a \ell_1^{e_1} \cdots \ell_t^{e_t})$.
\item[(2)] $ y^e \in G_{\mathcal{A}}(x^a \ell_1^{e_1} \cdots \ell_t^{e_t})$.
\item[(3)] $a \geq \max_i e_i$.
\end{enumerate}
\end{lemma}

\begin{proof}
The implication $(1) \to (2)$ is obvious. To show $(2) \to (3)$, suppose $a < e_j$ for some $j$; after renumbering the $\ell_i$, we may assume $j=1$. Let $v$ be the monomial valuation on $K(x,y)$ defined by setting $v(\ell_1)=0$ and $v(x)=-1$ (thus also $v(y)=v(\ell_i)=-1$ for every $i=2, \ldots, t$). By definition, the ring of $v$ is $V_{\ell_1}$ and it contains $\mathcal{A}$. But
$$ v \left( \frac{y^e}{x^a \ell_1^{e_1} \cdots \ell_t^{e_t}} \right) = -e + a + e_2 + \ldots + e_t = -e_1 + a < 0. $$
This shows $ \frac{y^e}{x^a \ell_1^{e_1} \cdots \ell_t^{e_t}} \not \in \mathcal{A} $, hence $y^e \not \in G_{\mathcal{A}}(x^a \ell_1^{e_1} \cdots \ell_t^{e_t})$.

To show $(3) \to (1)$, we argue by induction on $e$. If $t = 1$, then $e = e_1 \leq a$. Since $y = u_1^{-1} \ell_1 - u_1^{-1} x \in F(x \ell_1)$, Lemma~\ref{spaceF}(iii) gives $y^e \in F(x^e \ell_1^e)$, and then Lemma~\ref{spaceF}(i) gives $y^e \in F(x^a \ell_1^e)$. This covers in particular the case $e=1$.

Suppose $t \geq 2$, so that $e \geq 2$, and set $h := x^a \ell_1^{e_1} \cdots \ell_t^{e_t}$. For $j \in \{1,2\}$, the polynomial $h/\ell_j$ is of the same form: after discarding $\ell_j$ if $e_j = 1$, its exponents of the $\ell_i$ are positive, sum to $e-1$, and are all at most $\max_i e_i \leq a$. By the inductive hypothesis, $y^{e-1} \in F(h/\ell_j)$, hence $y^{e-1}\ell_j \in F(h)$ by Lemma~\ref{spaceF}(ii). Since $\ell_1 - \ell_2 = (u_1 - u_2)y$ with $u_1 \neq u_2$, we get
$$ y^e = (u_1-u_2)^{-1}\left(y^{e-1}\ell_1 - y^{e-1}\ell_2\right) \in F(h). $$
This concludes the proof.
\end{proof}

 \begin{cor}
 \label{cor:linform}
Adopt the notation of Lemma \ref{linearforms}. If $a \geq \max_i e_i$, then $y^k \in F(x^a \ell_1^{e_1} \cdots \ell_t^{e_t})$ for every $k \leq e$.
\end{cor}

\begin{proof}
The case $k = 0$ is clear. If $1 \leq k \leq e$, choose integers $0 \leq q_i \leq e_i$ with $q_1 + \cdots + q_t = k$. Applying Lemma~\ref{linearforms} to the $\ell_i$ with $q_i > 0$ (note that $\max_i q_i \leq \max_i e_i \leq a$), we get $y^k \in F(x^a \ell_1^{q_1} \cdots \ell_t^{q_t})$, which is contained in $F(x^a \ell_1^{e_1} \cdots \ell_t^{e_t})$ by Lemma~\ref{spaceF}(i).
\end{proof}

\begin{thm}
\label{Gproductlinearforms}
Let $D=K[x,y]$ and let $g \in D$ be a product of linear forms. Then $ G_{\mathcal{A}}(g) = F(g)$.
\end{thm}

\begin{proof}
By a linear change of basis we can write $g= x^a y^b \ell_1^{e_1} \cdots \ell_t^{e_t}$, where $\ell_i= x + u_iy$ with $u_i \in K^{\times}$, $u_i \neq u_j$ for $i \neq j$, and such that $a \geq b \geq e_1 \geq e_2 \geq \ldots \geq e_t.$
Set $e:= \sum_{i=1}^t e_i$. We can argue by induction on the degree of $g$. If $\deg(g)=1$, $g$ is a linear form and the result follows by Remark \ref{rem:valuations2}.
Assume then $\deg(g)>1$.

We need to prove the containment $G_{\mathcal{A}}(g) \subseteq F(g)$, since the opposite one is always true.
Let $f \in G_{\mathcal{A}}(g)$. 
Since $K \subseteq F(g)$, we can assume without loss of generality $f \in (x,y)$ and write $f= xh + \sum_{i=1}^{n}c_i y^i $ with $c_i \in K$ and $h \in D$. Since $\frac f g \in V_x$, we get $n \leq \deg_y(f) \leq \deg_y(g) = b+e$.
For $i \leq n$, let us show that $y^i \in F(g)$. If $i \leq b$, this is obvious. For $i > b$, it is enough to show that $y^{i-b} \in F(x^a \ell_1^{e_1} \cdots \ell_t^{e_t})$. For this we notice that $a \geq e_1$ and $i-b \leq n- b \leq e$. Hence, the assumptions of Lemma \ref{linearforms} are satisfied and the inclusion $y^{i-b} \in F(x^a \ell_1^{e_1} \cdots \ell_t^{e_t})$ follows by Corollary \ref{cor:linform}.

Thus, we have $ \sum_{i=1}^{n}c_i y^i \in F(g) \subseteq  G_{\mathcal{A}}(g)$. This shows that $xh \in G_{\mathcal{A}}(g)$. Moreover, $f \in F(g)$ if and only if $ xh \in F(g).$ But $g$ is divisible by $x$. From $xh \in G_{\mathcal{A}}(g)$, we get $ \frac{ xh}{g}= \frac{h}{gx^{-1}} \in \mathcal{A}$, hence $h \in G_{\mathcal{A}}(gx^{-1})$. By inductive hypothesis $G_{\mathcal{A}}(gx^{-1})=F(gx^{-1})$. It follows that $h \in F(gx^{-1})$ and therefore $xh \in F(g)$. The proof is now complete.
\end{proof}

 \begin{cor}
 \label{cor:Whomogeneous}
 Let $D=K[x,y]$ and let $W \subseteq D$ be any saturated multiplicatively closed set generated by linear forms.
 The following conditions are equivalent for coprime elements $f,g \in D$:
\begin{itemize}
\item[(i)] $ \frac{f}{g} \in R_{W}(D).$
\item[(ii)] $ g \in W$ and $ f \in F(g). $
\item[(iii)] $ g \in W$ and $ f \in G(g). $
\item[(iv)] $ g \in W $ and $ f \in G_{\overline{R(D)}}(g). $ 
\item[(v)] $ g \in W $ and $ f \in G_{\mathcal{A}}(g). $
\end{itemize} 
\end{cor}

\begin{proof}
Every element of $W$ is a product of linear forms. Thus, all the
conditions $(ii)$, $(iii)$, $(iv)$, $(v)$ are equivalent by Theorem \ref{Gproductlinearforms}. 
The implication $(i) \to (iii)$ follows by Lemma \ref{lemw1} and from the containment $ R_{W}(D) \subseteq R(D)$.
Finally $(ii) \to (i)$ follows by Remark \ref{rem:F(g)}.
\end{proof}

We now prove that any ring of the form $R_W(D)$, for $W$ saturated and generated by linear forms, is completely integrally closed (more specifically, we show that it is an intersection of DVRs). We consider the case where $W$ contains at least two linearly independent linear forms $x$ and $y$, since otherwise $R_W(D) \cong K[x]$ and the result is straightforward.

\begin{rem}
 \label{rem:valuations3}
Let $f \in K[x,y]$ be a polynomial. Denote by $f_h$ the homogeneous component of $f$ of largest degree. It can be immediately checked that $v_x(f) = -\deg_y(f) \geq -\deg(f)$ and equality holds if and only if $x$ does not divide $f_h$. By linear change of variable, we obtain the analogous property for every $v_{\ell}$. It follows that 
for every linear form $\ell$ and $f \in K[x,y]$,
$v_{\ell}(f) \geq -\deg(f)$ and equality holds if and only if $\ell$ does not divide $f_h$.
\end{rem}

\begin{lemma}
\label{lem:vallin}
The following statements hold:
\begin{enumerate}
\item[(i)] For $f \in K[x,y]$, $ \frac{f}{x^e} \in V_x \cap V_y $ if and only if $f \in F(x^e)=\langle 1,x,\ldots,x^e \rangle_K$.
\item[(ii)] If $g=\ell_1^{e_1} \cdots \ell_t^{e_t}$ is a product of powers of distinct linear forms with $t \geq 2$, $f \in K[x,y]$, and $\frac{f}{g} \in \bigcap_{i=1}^t V_{\ell_i}$, then $\deg(f) \leq \deg(g)$.
\item[(iii)] If $g=\ell_1^{e_1} \cdots \ell_t^{e_t}$ is a product of powers of distinct linear forms with $t \geq 2$, then $G_{\mathcal{A}}(g)=G_{\bigcap_{i=1}^t V_{\ell_i}}(g)$.
\end{enumerate}
\end{lemma}

\begin{proof}
$(i)$ If  $ \frac{f}{x^e} \in V_x \cap V_y $, then $\deg_x(f) \leq e$ and $\deg_y(f)=0$, hence $f \in F(x^e)$. The converse is straightforward.

$(ii)$ Denote by $f_h$ the homogeneous component of $f$ of largest degree. We can write $f_h=\ell_1^{a_1} \cdots \ell_t^{a_t}\phi$ where $\phi$ is a homogeneous polynomial not divisible by any of the linear forms $\ell_1, \ldots, \ell_t$ and $a_i \geq 0$. For each $j$, since $v_{\ell_j}(\ell_i)=-1$ if $i \neq j$ and zero otherwise, 
 using Remark \ref{rem:valuations3} and the fact that $v_{\ell_j}$ is monomial, we get 
\[ -\sum_{i\neq j} e_i = v_{\ell_j}(g) \leq v_{\ell_j}(f) \leq v_{\ell_j}(f_h) = \left(-\sum_{i\neq j} a_i\right) - \deg(\phi).\] Thus, for each $j$, $\sum_{i\neq j} e_i \geq \sum_{i\neq j} a_i $ which, as $t \geq 2$, implies that there exists at least one $j$ such that $e_j \geq a_j$. Without loss of generality say that $e_1 \geq a_1$.

By way of contradiction assume $\deg(f)=\sum_{i=1}^t a_i+\deg(\phi) > \deg(g)$. 
From this we obtain
$$  -v_{\ell_1}(f) \geq -v_{\ell_1}(f_h) = \sum_{i=2}^t a_i+\deg(\phi) >\deg(g) -a_1 \geq \deg(g)-e_1 = -v_{\ell_1}(g).  $$ This shows $v_{\ell_1}(f)<v_{\ell_1}(g) $, contradicting $\frac{f}{g} \in V_{\ell_1}$.

$(iii)$ If $g$ is divisible by all the linear forms in $K[x,y]$ ($K$ is finite in this case), then $\mathcal{A} = \bigcap_{i=1}^t V_{\ell_i}$ and we are done. Otherwise, by definition we have the containment
$G_{\mathcal{A}}(g) \subseteq G_{\bigcap_{i=1}^t V_{\ell_i}}(g)$. Pick $f \in G_{\bigcap_{i=1}^t V_{\ell_i}}(g) $. By $(ii)$, $\deg(f) \leq \deg(g)$. Let $\ell$ be a linear form not dividing $g$. By Remark \ref{rem:valuations3}, we have
$ v_{\ell}\left( \frac{f}{g}\right) = v_{\ell}\left( \frac{1}{g}\right) -v_{\ell}\left( \frac{1}{f}\right) = \deg(g)+v_{\ell}( f) \geq \deg(g)-\deg(f) \geq 0$. It follows that $\frac{f}{g} \in \bigcap_{\ell} V_{\ell}= \mathcal{A}$.
\end{proof}

\begin{thm}
\label{thm:normality}
Let $W$ be a saturated multiplicatively closed set generated by linear forms and containing $x,y$. Denote by $\mathcal{A}_W$ the intersection of all valuation rings of the form $V_{\ell}$, for $\ell \in W$ a linear form.
Then $R_W(D)= \mathcal{A}_W \cap W^{-1}D$, which is a completely integrally closed domain.
\end{thm}

\begin{proof}
The containments $R_W(D) \subseteq R(D) \cap W^{-1}D \subseteq \mathcal{A}_W \cap W^{-1}D$ are clear. Pick $ \frac{f}{g} \in \mathcal{A}_W \cap W^{-1}D $ with $f,g \in D$ coprime polynomials. Then $g \in W$ and we can write $g=\ell_1^{e_1} \cdots \ell_t^{e_t}$ as a product of powers of distinct linear forms in $W$. If $t \leq  1$,  after a linear change of variables  we get $f \in F(g)$ from Lemma \ref{lem:vallin}(i). If $t \geq 2$, we observe that $ \mathcal{A}_W \subseteq \bigcap_{i=1}^t V_{\ell_i} $ and
use Lemma \ref{lem:vallin}(iii) to obtain $f \in G_{\mathcal{A}}(g)$.
 In both cases Corollary \ref{cor:Whomogeneous} yields $ \frac{f}{g} \in R_W(D). $ Now, recall that $ W^{-1}D $ is a UFD, hence an intersection of DVRs. From this we get that $R_W(D)$ is also an intersection of DVRs, hence $R_W(D)$ is completely integrally closed.
\end{proof}

\section{A collection of valuations associated to homogeneous elements} \label{sec:valuations}

Starting from this section, we continue to work in the ring $D=K[x,y]$, assuming that $K$ is not algebraically closed, and we extend the theory of the previous section to study the ring $R_H(D)$ and its integral closure.
Our first purpose is to define valuation overrings of $R(D)$ associated to homogeneous irreducible polynomials, as done in Construction \ref{rem:valuations} for the linear forms.

Recall that any homogeneous irreducible polynomial in $K[x,y]$ can be factored as a product of linear forms in some ring $L[x,y]$, where $L$ is a finite algebraic extension of $K$.

\begin{construction}
\label{construction1} 
Let $g\in D=K[x,y]$ be a nonconstant homogeneous irreducible polynomial.  Then there is a finite field extension $L/K$ such that $g = c \cdot (\ell_1 \ell_2 \cdots \ell_t)^e$, where $c \in K^\times$, $t\geq 1$, the $\ell_i \in L[x,y]$ are pairwise coprime linear forms, and $e$ is some power of $p$, where $p=1$ if $\chr K =0$, and otherwise $p=\chr K$.  One sees this by dehomogenizing $g$, using  \cite[Proposition V.6.1]{La-algebra}, and rehomogenizing.  
Define a monomial valuation $w$ over $L(x,y)$ by setting $w(u)=0$ for every $u \in L^{\times}$, $w(\ell_1)= t-1$ and $w(\ell) = -1$ for any linear form $\ell$ not proportional to $\ell_1$.

Call $\mathcal{W}$ the valuation ring associated to $w$; clearly this has value group $\Z$. 
Let $v_g$ be the contraction of $w$ to the field $K(x,y)$, and denote by $V_g$ the corresponding valuation ring. Notice that $v_g(g)=0$, and that the value group of $v_g$ is $\Z$ since a $K$-linear form not dividing $g$ has value $-1$.
If $g$ is linear, then $L=K $ and $V_g$ coincides with the valuation ring defined in Construction \ref{rem:valuations}.
\end{construction}

In the above construction, it is important to notice that $V_g$ does not depend on the choice of the linear form $\ell_1$ among those dividing $g$ in $L[x,y]$. Indeed, if $g=c\cdot (\ell_1 \ell_2 \cdots \ell_t)^e$ and $t \geq 2$, since we can assume $L$ to be the splitting field of $g$, it is a normal extension of $K$. Therefore, if $\mathcal{W}'$ is
a valuation ring defined in analogous way as $\mathcal{W}$ but switching $\ell_1$ with some other $\ell_i$, we get that $\mathcal{W}$ and $\mathcal{W}'$ are conjugate with respect to the action of Aut$(L/K)$ and, intersected with $K(x,y)$, they yield the same valuation ring $V_g$.

 \begin{thm}
\label{thm:irrhom}
 Let $g \in D=K[x,y]$ be a homogeneous irreducible polynomial.
 Then, $V_g$ is a valuation overring of $R(D)$ and the field $L(g)$ is contained in $\mathcal{W}$.
\end{thm}

\begin{proof}
Write $g = c\cdot (\ell_1 \cdots \ell_t)^e$.
If $t=1$ and  $g=c \cdot \ell_1^e$ is a scalar multiple of a power of a linear form (in this case either $L=K$ or $L$ is a purely inseparable field extension of $K$), we get $w(\ell_1)=0$.
Hence, any element of $L[x,y] $ takes non-positive $w$-value and therefore
$  R(L[x,y]) \subseteq \mathcal{W}$. It follows that
$$ R(D) \subseteq R(L[x,y]) \cap K(x,y) \subseteq \mathcal{W} \cap K(x,y) = V_g.  $$
Suppose then $t \geq 2$. In this case $\ell_i \not \in K[x,y]$ for every $i$.
To show the inclusion $R(D) \subseteq V_g$, we need to show that $v(f)\leq 0$ for every $f \in D$. 
By definition and basic field theory, $g$ is (up to a scalar multiple) the polynomial in $D$ of minimal degree divisible by $\ell_1$ in $L[x,y]$. It follows that
given $f \in D$, then $\ell_1$ divides $f$ in $L[x,y]$ if and only if $g$ divides $f$ in $D$.

Now write $f=\sum_{i,j} u_{ij} x^i y^j$ with $u_{ij} \in K$. Since $v(g)=0$, to compute $v(f)$ we can reduce to the case where $g$ does not divide $f$, thus also $\ell_1$ does not divide $f$. Write $\ell_1 = x + \xi y$ for some $\xi \in L \setminus K$. In this way, we can write
$$ f = \sum_{i,j} u_{ij} (\ell_1 - \xi y)^i  y^j = \sum_{i,j} u_{ij} (-\xi)^{i} y^i y^j + \sum_{i,j} u_{ij} \sum_{k=1}^i \binom{i}{k} \ell_1^k y^{i-k} (-\xi)^{i-k} y^j. $$
Since $\ell_1$ does not divide $f$, the term $\Psi:= \sum_{i,j} u_{ij} (-\xi)^{i} y^i y^j$ is nonzero. Moreover, the valuation $w$ is monomial in $\ell_1$ and $y$ and therefore 
$v(f) = w(f) \leq w(\Psi) \leq 0 $, since $w(y)=-1$. This proves the inclusion $R(D) \subseteq V_g$.

 To show that $L(g)$ is contained in $\mathcal{W}$, observe first that $R(D) \subseteq \mathcal{W}$ and that every nonzero element of $K[g]$ can be written as a power of $g$ times a unit in $R(D)$ \cite[Proof of Lemma 3.2.6]{nmeGu-recompsurvey}. Since $w(g)=0$, it follows that $w(\phi)=0$ for every nonzero $\phi \in K[g]$; hence $w$ is trivial on $K(g)$. As $L(g)$ is algebraic over $K(g)$, it follows from \cite[Lemma VI.8.1.2]{Bour-CA} that $w$ is trivial on $L(g)$.  Thus $L(g) \subseteq \mathcal{W}$. 
\end{proof}

\begin{rem}
\label{rem:primep_g}
The previous theorem shows that if $g \in D$ is homogeneous and irreducible, then the prime ideal $\p_g$ of $R(D)$ is nonzero. Indeed, since $V_g$ is an overring of $R(D)$ (and not a field) and $\frac 1 g$ is not in the maximal ideal of $V_g$, the center of $V_g$ on $R(D)$ is a nonzero prime ideal not containing $\frac 1 g$. But $\p_g$ is the unique largest prime ideal not containing $\frac 1 g$, hence it contains the center of $V_g$ and it is nonzero. 
It is also non-maximal since $\frac 1 g$ is not a unit. 
By \cite[Theorem 4.4]{nmeGuLo-poly} $R(D)$ has dimension 2, hence $\p_g$ must have height one so must coincide with the center of $V_g$ on $R(D)$, and by \cite[Theorem 3.2.7]{nmeGu-recompsurvey}, $R(D)/\p_g$ is a DVR. By \cite[Theorem 3.3.6]{nmeGu-recompsurvey}, it therefore follows that for every $e \geq 1$, $G_{\overline{R(D)}}(g^e)=G(g^e)=F(g^e)=\langle 1, g, \ldots, g^e \rangle_K$.   
\end{rem}

\begin{rem}
\label{rem:setting1}
We note the following facts:
\begin{itemize}
\item Given $f,g \in D$ with $g$ homogeneous and irreducible, since $V_g$ is defined as a monomial valuation over a field $L(x,y)$ with $L$ a finite algebraic extension of $K$, we have that $v_g(f)$ is equal to the minimum of the values of the homogeneous components of $f$. \\

\item Analogously as in the case where $g$ is linear (see Remark \ref{rem:valuations3}), if $f \in D$ and $f_h$ is its homogeneous component of largest degree,
we have $v_g(f) \geq -\deg(f)$ and equality holds if $g$ does not divide $f_h$.

Indeed, 
we can write $f = \sum_{i,j} u_{ij} \ell_1^i  y^j$ in the basis of $L[x,y]$ spanned by $\ell_1$ and $y$ (of course $\ell_1 \neq y$ since $g$ is irreducible and we can assume it is not linear).
 The value of $f$ is the minimal value of a monomial $ \ell_1^i  y^j $ such that $u_{ij} \neq 0$. Since $w(\ell_1) \geq 0$ and $v(y)=-1$, this value is minimized if $i=0$ and $j=\deg (f)$.
 If $g$ does not divide $f_h$, then also $\ell_1$ does not divide $f_h$ and the coefficient $u_{0 ,\deg f}$ is nonzero. Therefore, $v(f)=-\deg(f)$.
\end{itemize}
\end{rem}

\section{The elements of $\overline{R_{H}(D)}$} \label{sec:RHclosure}
In this section, we characterize the elements of the integral closure of $ R_{H}(D) $.  This will also provide an algorithmic characterization of the elements of $\overline{R(D)}$ having homogeneous denominator. We adopt the following notation:

\begin{nota}\label{not:delta}
For any nonconstant homogeneous polynomial $g \in K[x,y]$, we write $g = \prod_{i=1}^t g_i^{e_i}$, where $t\geq 1$, each $e_i \geq 1$, the $g_i$ are homogeneous, irreducible and pairwise coprime, and $\deg g_i^{e_i} \geq \deg g_{i+1}^{e_{i+1}}$ for $1\leq i <t$.  Then we set $\delta(g) := \sum_{i=2}^t \deg(g_i^{e_i}) = \deg(g) - \deg(g_1^{e_1})$.  We write simply $\delta$ when it is clear to which $g$ we refer. As we shall see, $\delta(g)$ will act as a sort of threshold for determining which graded pieces of $D$ are contained in $G_{\overline{R(D)}}(g)$.

For each irreducible homogeneous polynomial $g$, let $V_g$ be the valuation overring of $R(D)$ (and $v_g$ the corresponding valuation) centered on $\p_g$ as in Construction~\ref{construction1} and Remark \ref{rem:primep_g}.
\end{nota}

\begin{rem}
\label{rem:setting2}
We note the following facts:
\begin{itemize}
\item If $t=1$, $g=g_1^{e_1}$ is the power of an irreducible homogeneous polynomial $g_1$. By Remark \ref{rem:primep_g}, we have $G_{\overline{R(D)}}(g)=F(g)$. 
Thus, if $f \in F(g)$, by Remark \ref{rem:F(g)} we get $\frac f g \in R_H(D)$ which implies $\frac f g \in \overline{R(D)}$, which in turn implies $f \in G_{\overline{R(D)}}(g)=F(g)$. It follows that $\frac f g \in \overline{R(D)}$  if and only if $\frac f g \in R_H(D)$, and if and only if $f \in F(g)=\langle 1, g_1, \ldots, g_1^{e_1} \rangle_K$. 
 Therefore, the case $t=1$ is done and in the following we will assume $t \geq 2$. \\
 
\item When $t\geq 2, $ the elements $g_i$ are pairwise coprime also in $ \overline{K}[x,y]$. 
To see this, first we may assume without loss of generality that  all but at most one of the $g_i$ are coprime with $y$ over $K$. If say $g_t=y$ then for any $i<t$, $y$ does not divide $g_i$ over $L$ (or else it would over $K$), and hence $g_i, g_t$ are coprime.  So from now on, we consider a pair $g_i, g_j$ such that $g_i, g_j$ are coprime and neither is a scalar multiple of $y$.  Set $h_i := g_i(z,1), h_j := g_j(z,1) \in K[z]$, which are coprime in $K[z]$.  We may assume $h_i, h_j$ are monic.  If $g_i, g_j$ share a common factor in $\bar{K}[x,y]$, they must have a factor of the form $x-\alpha y$ for some $\alpha \in \bar K$.  Thus, $h_i, h_j$ have $z-\alpha$ as a common factor in $\bar K[z]$, so that $\alpha$ is a \emph{root} of both polynomials. But then $h_i$ and $h_j$ must both be the minimal polynomial of $\alpha$, so that $h_i=h_j$.  Thus, $g_i=g_j$, contradicting our assumption.
\end{itemize}
\end{rem}

\begin{rem}
\label{rem:recall}
We also observe some general facts about a valuation ring $V$ containing $K$ with fraction field $\overline{K}(x,y)$. Let $v$ be the associated valuation.  Note that since $v$ is trivial on $K$ and $\overline{K} / K$ is algebraic, $v$ is trivial on $\overline{K}$. 
\begin{itemize}
\item If the value $v(\ell)$ is constant for any linear form $\ell \in \overline{K}[x,y]$ and $f$ is a homogeneous polynomial, then $v(f)=\deg(f)v(\ell)$. Indeed, $f$ factors in $ \overline{K}[x,y] $ as a product of linear forms. \\
\item If instead $\ell_1, \ell_2 \in \overline{K}[x,y]$ are coprime linear forms and $v(\ell_1)< v(\ell_2)$, then for every other linear form $\ell$ coprime with $\ell_2$, we have $v(\ell)=v(\ell_1)$. 

In this second case, suppose, after a linear change of variables, that  $v(x)< v(y)$
and $\phi = \sum_{i=0}^d u_i x^i y^{d-i}$ is a homogeneous polynomial not divisible by $y$. Then $u_d \neq 0$, and, for every $i < d$, $v(x^d) < v(u_i x^i y^{d-i}). $ It follows that $v(\phi)= v(x^d)= v(x) \deg(\phi).$
\end{itemize}
\end{rem}

The next lemma shows that for a rational function $\frac f g$ with $f,g$ homogeneous, the condition $\deg(f) \leq \delta(g) $ does not depend on the representative of the fraction.

\begin{lemma}
    \label{lem:gcddelta}
    Let $f,g \in D$ be homogeneous polynomials and suppose $\deg(f) \leq \delta(g) $. Let $\theta$ be the GCD of $f,g$ and set $\phi := \frac f \theta$ and $\gamma := \frac g \theta$. Then $\deg(\phi) \leq \delta(\gamma)$. Moreover, if $\deg(f) < \delta(g) $, then $\deg(\phi) < \delta(\gamma)$.
\end{lemma}

\begin{proof}
    Write $g = \prod_{i=1}^t g_i^{e_i}$ as in Notation \ref{not:delta} and $\theta = \prod_{i=1}^t g_i^{r_i}$, where $0 \leq r_i \leq e_i$ for each $1\leq i \leq t$.  Note that $\frac f g = \frac \phi \gamma$ and that $\phi,\gamma$ are relatively prime.  For each $1\leq j \leq t$, let $d_j := \deg (g_j)$.  There is some $1 \leq i \leq t$ such that $\delta(\gamma) = \deg(\gamma) - (e_i -  r_i) d_i =\sum_{j\neq i}  (e_j - r_j) d_j$.  Since $e_i d_i = \deg g_i^{e_i} \leq \deg g_1^{e_1} =e_1 d_1$, we have $\sum_{j\neq 1} e_j d_j \leq \sum_{j\neq i} e_j d_j$.

We have \begin{align*}
\deg (\phi) &= \deg (f) - \sum_{j=1}^t r_j d_j \leq \delta(g) - \sum_{j=1}^t r_j d_j = \sum_{j=2}^t e_j d_j - \sum_{j=1}^t r_j d_j \\
&\leq \sum_{j\neq i} e_j d_j - \sum_{j=1}^t r_j d_j = \sum_{j\neq i} (e_j-r_j) d_j - r_i d_i = \delta(\gamma) - r_i d_i \leq \delta(\gamma).
\end{align*}
If $\deg (f) < \delta(g)$, the first of the above inequalities is strict and therefore $\deg(\phi) < \delta(\gamma)$.
\end{proof}

We are ready to prove the main theorem of this section. Recall that by a classical theorem of Krull \cite[Theorem 10.4]{Mats}, the integral closure of an integral domain $T$ in its fraction field is equal to the intersection of all the valuation overrings of $T$.

 \begin{thm}
\label{thm:homfact}
Let $g= g_1^{e_1} \cdots g_t^{e_t}$ and $\delta := \delta(g)$ as in Notation~\ref{not:delta}.
Let $f \in D$ be any polynomial. The following assertions hold: 
\begin{itemize}
\item[(i)] If $\deg(f) \leq \delta$, then $\frac{f}{g} \in \overline{R_H(D)} \subseteq \overline{R(D)}$.
\item[(ii)] If $f \in (x,y)^{\delta+1}$ and $g_1$ does not divide $f$, then $\frac{f}{g} \not \in V_{g_1}$. In particular $ \frac{f}{g} \not \in \overline{R(D)}$. 
\end{itemize}
\end{thm}

\begin{proof}
We first prove (i) and start from the case where $f$ is also  homogeneous. By Lemma \ref{lem:gcddelta}, it is not restrictive to assume that $f$ and $g$ are coprime. Let $V$ be a valuation overring of $R_H(D)$. Thus, for every homogeneous polynomial $\phi \in H$, we have $v(\phi) \leq 0$. We aim to show that $ \frac{f}{g} \in V.  $
By an abuse of notation, we still denote by $v$ one of its extensions to the field $ \overline{K}(x,y). $

If the value $v(\ell)$ is constant for any linear form $\ell \in \overline{K}[x,y]$, then by Remark \ref{rem:recall}, we have 
\begin{equation*}
\label{eqneeded1}
v \left(\frac{f}{g} \right) = v(\ell)(\deg(f) -\deg(g)) \geq 0,
\end{equation*} 
since $v(\ell)\leq 0$ and $ \deg(f) -\deg(g) \leq 0$.  

Thus, we can assume that,
 up to a linear change of variables, there exists a finite algebraic extension $L$ of $K$ (possibly $L=K$) and a linear form $\ell \in L[x,y]$ such that $ v(\ell) > v(y)  $ and, for every other linear form $\ell'$ coprime with $\ell$, we have $v(\ell')=v(y) \leq 0$.
 Notice that all the valuations of the form $v_{g_i}$ have this property as well as all the valuation overrings of $R_H(D)$ such that $v(x) \neq v(y)$. 

For a homogeneous polynomial $\phi=\ell^a \phi'$ with $a \geq 0$, $\phi'$ not divisible by $\ell$, by Remark \ref{rem:recall}, we have $$v(\phi)= av(\ell)+ v(\phi')= av(\ell)+v(y) \deg(\phi') \geq v(y)(a+\deg(\phi'))= v(y)\deg(\phi),$$ and equality holds if and only if  $a=0$, which means that $\ell$ does not divide $\phi$.
Therefore, if $\ell$ does not divide $g$, we get
\begin{equation*}
\label{eqneeded2}
v \left(\frac{f}{g} \right) = v \left( \frac{1}{g}\right)- v \left( \frac{1}{f}\right) = -v(y)\deg(g) +v(f) \geq -v(y)(\deg(g)-\deg(f)) \geq 0.
\end{equation*} 

Suppose instead that $\ell$ divides $g$.
By Remark \ref{rem:setting2}, the polynomials $g_i$ are pairwise coprime also in $\overline{K}[x,y]$. Hence, only one of the elements $g_i$ can be divisible by $\ell$ in $L[x,y]$ and therefore there exists $i$ such that $v(g_i) > v(y)\deg(g_i)$, while $v(g_j) = v(y)\deg(g_j)$ for $j \neq i$. 
Thus, since $v(g_i) \leq 0$, we have $$v \left( \frac{1}{g} \right)= -v(g)= -v(y)(\deg(g)-\deg(g_i^{e_i}))-v(g_i^{e_i}) \geq -v(y)(\deg(g)-\deg(g_i^{e_i})).$$ Moreover, since $f,g$ are coprime, $\ell$ cannot divide $f$ and we have $v(\frac{1}{f}) = -v(y)\deg(f)$.
Recalling that, by the assumption in Notation \ref{not:delta}, we have $\deg(g_1^{e_1}) \geq \deg(g_i^{e_i})$, it follows that 
\begin{gather*}
\label{eqneeded3}
v \left(\frac{f}{g} \right) = v \left( \frac{1}{g}\right)- v \left( \frac{1}{f}\right) \geq  -v(y)(\deg(g)-\deg(g_i^{e_i})-\deg(f)) \geq \\ \geq -v(y)(\deg(g)-\deg(g_1^{e_1})-\deg(f)) = -v(y)(\delta - \deg(f)) \geq 0.
\end{gather*} 
This shows that for any choice of valuation overring of $R_H(D)$, the fraction $\frac{f}{g}$ has non-negative value, hence $\frac{f}{g}\in \overline{R_H(D)}$.

If $f$ is not homogeneous, we write $f = \sum_{i=0}^q f_i$, where each $f_i$ is a homogeneous polynomial of degree $i$, and $q=\deg (f)$.  Then for each $f_i$, we have $\deg (f_i) = i \leq q \leq \delta(g)$, so by the above, we have $\frac{f_i}{g} \in \overline{R_H(D)}$ (in case $f_i$ and $g$ are not coprime we can reduce the fraction by Lemma \ref{lem:gcddelta}).  Thus, $\frac f g = \sum_{i=0}^q \frac{f_i}{g} \in \overline{R_H(D)}$.

Let us now prove (ii). By Remark \ref{rem:setting1}, the value $v_{g_1}(f)$ is equal to the minimum of the values of the homogeneous components of $f$. By assumption we can find a homogeneous component $\phi$ of $f$ that is not divisible by $g_1$. Then, from $f \in (x,y)^{\delta+1}$ we obtain $\deg(\phi) > \delta$, hence by the second part of Remark \ref{rem:setting1},
  $$v_{g_1}\left( \frac{f}{g} \right) \leq v_{g_1}\left( \frac{\phi}{g} \right) = -\deg(\phi) +\deg(g)-\deg(g_1^{e_1})= \delta-\deg(\phi)<0. $$ This shows $\frac f g \not \in \overline{R(D)}$ and concludes the proof.
\end{proof}

\begin{cor}
\label{cor:intersectionR_H1}
Let $f,g \in D$ be coprime.
The following conditions are equivalent:
\begin{itemize}
\item[(1)] $\frac{f}{g} \in \overline{R_H(D)}$.
\item[(2)] $g$ is homogeneous and $\frac{f}{g} \in \overline{R(D)}$.
\item[(3)] $g= g_1^{e_1} \cdots g_t^{e_t}$ is homogeneous, $\deg(f) \leq \deg(g)$, and $\frac{f}{g} \in \bigcap_{i=1}^t V_{g_i}$.
\end{itemize}
\end{cor}
\begin{proof}
We have clear containments $ \overline{R_H(D)} \subseteq \overline{R(D)} \subseteq \bigcap_{i=1}^t V_{g_i}. $
The implication $(1) \to (2)$ follows then immediately by Lemma \ref{lemw1}. The implication $(2) \to (3)$ follows since the ring $\lbrace \frac{a}{b} \, : \, a,b \in D^\circ, \deg(a) \leq \deg(b) \rbrace \cup \{ 0\}$ is a valuation overring of $R(D)$,
 thus for every $\frac{f}{g} \in \overline{R(D)}$ we must have $\deg(f) \leq \deg(g)$.

We prove the implication $(3) \to (1)$ by induction on $\deg(g)$. Write $g=g_1^{e_1} \cdots g_t^{e_t}$ as in Notation \ref{not:delta}. If $\deg(g)=0$, then $\deg (f)=0$ as well and $f/g \in K \subseteq \overline{R_H(D)}$. If $\deg(g)=1$, then $g=g_1$ and from $\frac{f}{g} \in  V_{g}$, we get $f \in V_{g}$, hence $\frac{1}{f} \not \in \p_g$, which implies $f \in K[g]$ by \cite[Lemma 3.3.5]{nmeGu-recompsurvey}. From the inequality $\deg(f) \leq \deg(g)$, we must have $f \in \langle 1, g \rangle_K$, yielding $\frac{f}{g} \in R_H(D) \subseteq \overline{R_H(D)}$.

Assume  $\deg(g)>1$ and observe that by Theorem \ref{thm:homfact}, if $ \deg(f) \leq \delta:= \deg(g)-\deg(g_1^{e_1}),  $ then $\frac{f}{g} \in \overline{R_H(D)}$. If $\deg(f) > \delta,   $ we write $f = f_1 + f_2$ with $f_1 \in (x,y)^{\delta + 1}$ and $\deg(f_2) \leq \delta$ and clearly from $\frac{f}{g} \in \bigcap_{i=1}^t V_{g_i}$ and $\frac{f_2}{g} \in \overline{R_H(D)}$, we obtain $\frac{f_1}{g} \in \bigcap_{i=1}^t V_{g_i}$.
But the second statement of Theorem \ref{thm:homfact} implies that $g_1$ must divide $f_1$, otherwise $ \frac{f_1}{g} $ would not be in $V_{g_1}$. Thus, $\frac{f_1g_1^{-1}}{gg_1^{-1}} = \frac{f_1}{g} \in \bigcap_{i=1}^t V_{g_i}$ and by inductive hypothesis we get $ \frac{f_1}{g} = \frac{f_1g_1^{-1}}{gg_1^{-1}} \in \overline{R_H(D)}$. It follows that $\frac{f}{g} \in \overline{R_H(D)} $.
 \end{proof}

As we saw in Theorem \ref{thm:normality}, the ring $R_{\mathcal{L}}(D)$ is completely integrally closed.
We can now show that the same holds for the integral closure of $R_H(D) $.

\begin{cor}
\label{cor:intersectionR_H2}
Let $\mathcal{A}_H$ be the intersection of all the valuation rings of the form $V_g$ for $g \in D$ homogeneous and irreducible.
Then, $ \overline{R_H(D)} = \overline{R(D)} \cap H^{-1}D = \mathcal{A}_H \cap H^{-1}D $. In particular, $\overline{R_H(D)} $ is an intersection of DVRs, hence completely integrally closed.
\end{cor}

\begin{proof}
The containments $\overline{R_H(D)} \subseteq \overline{R(D)} \cap H^{-1}D  \subseteq \mathcal{A}_H \cap H^{-1}D $ are straightforward. For $ \frac{f}{g} \in \mathcal{A}_H \cap H^{-1}D $ and $f,g \in D$ coprime, we must have $g \in H$ by Lemma \ref{lemw1}. Thus, write $g= g_1^{e_1} \cdots g_t^{e_t}$ as in Notation \ref{not:delta}, and observe that $ \frac{f}{g} \in \mathcal{A}_H \subseteq \bigcap_{i=1}^t V_{g_i} $. It is then enough to show that $\deg(f) \leq \deg(g)$ and apply Corollary \ref{cor:intersectionR_H1}. Since $D$ contains infinitely many distinct irreducible homogeneous polynomials, we can find $\phi$ irreducible and homogeneous that divides  neither $g$ nor the homogeneous component of $f$ of largest degree. Hence,
$$ 0 \leq v_{\phi} \left( \frac{f}{g} \right) = v_{\phi}(f) - v_{\phi}(g) = -\deg(f)+\deg(g).   $$
Finally, $H^{-1}D$ is an intersection of DVRs since it is a UFD. Hence also $\overline{R_H(D)} $ is an intersection of DVRs. 
 \end{proof}

\begin{rem}
\label{rem:algorithm}
The proof of Theorem \ref{thm:homfact} provides an algorithm that establishes whether a given rational function $\frac{f}{g}$, with $f,g$ coprime elements of $D$ and $g$ homogeneous, is in $\overline{R_H(D)}$, and equivalently in $\overline{R(D)}$.  First, if $\deg(f) > \deg(g)$, the answer is NO by Corollary~\ref{cor:intersectionR_H1}. Otherwise, proceed as follows.
If $g$ is constant, then so is $f$, and the answer is YES. If not, write $f = f_1 + f_2$ with $f_1 \in (x,y)^{\delta + 1}$ and $\deg(f_2) \leq \delta$. Then $\frac{f}{g} \in \overline{R_H(D)}$ if and only if $\frac{f_1}{g} \in \overline{R_H(D)}$. Hence, if $f_1=0$, the answer is YES.
Else, check whether $g_1$ divides $f_1$. If not then the answer is NO, if yes replace $f, g$ by $\frac{f_1}{g_1}, \frac{g}{g_1}$ and iterate the procedure.  Since $\deg(f_1) \leq \deg(f) \leq \deg(g)$, the inequality $\deg(f) \leq \deg(g)$ is preserved at each step, and since $\deg(g)$ strictly decreases, the procedure terminates. 
\end{rem}

\section{The elements of $ R_H(D)$} \label{sec:RH}

In this section, under the extra assumption of working over an infinite field, we are able to characterize the rational functions $\frac f g$, with $f,g \in D$ and $g$ homogeneous, that are in $R(D)$, showing also that they are equivalently in $R_H(D)$.
In the previous section, we gave a characterization of the rational functions in $\overline{R(D)}$ with homogeneous denominator, so the next task is to understand which such elements are really in $R(D)$.

It is in general not easy to prove that some element of $\overline{R(D)}$ is not in $R(D)$. We first provide a criterion that works over arbitrary fields, but with the assumption $\deg(f)=\delta(g)$, which is the threshold value defined in Notation \ref{not:delta}. As a consequence of this criterion, we can prove that any ring $R_W(D)$, such that
$W $ contains $x,y$ and 
some homogeneous irreducible non-linear polynomial, is not integrally closed. This shows a completely different behavior of multiplicatively closed sets containing non-linear irreducible elements, with respect to those generated only by linear forms (as seen in Theorem \ref{thm:normality}).

We start by proving a general statement, based on valuations, giving a condition that forces an element to avoid a reciprocal complement.

 \begin{lemma}
\label{lem:valcriterion}
 Let $R$ be an integral domain and $V$ be a valuation overring of $R$. Let $\alpha, \beta \in V$ be such that $v(\alpha)< v(\beta)$ (possibly $\beta = 0$ and $v(\beta)=\infty$). Suppose that for every $\theta \in R$ such that $v(\theta)=v(\alpha)$, one has $v(\alpha+\theta)= v(\alpha)$. Then $\alpha+ \beta \not \in R$. 
\end{lemma}

\begin{proof}
By way of contradiction, if $ \alpha + \beta \in R$, set $\theta= -\alpha-\beta \in R$. It follows that $v(\theta)=v(\alpha)$, and $v(\alpha+\theta)=v(\beta)> v(\alpha)$.
\end{proof}

\begin{cor}
 \label{cor:valcriterion}
Let $R(D)$ be the reciprocal complement of an integral domain $D$ and let $V$ be a valuation overring of $R(D)$. Let $\alpha, \beta \in V$ be such that $v(\alpha)< v(\beta)$. Suppose that either $v(\alpha)=0$ or $\m_V$ is principal generated by $\alpha$. Suppose also that for every $\theta = \frac{1}{x_1}+ \ldots + \frac{1}{x_c} \in R(D)$ (with $x_1, \ldots, x_c \in D$, $c \geq 1$) such that $v(\theta)=v(\alpha)=v(\frac{1}{x_i})$ for every $i$, one has $v(\alpha+\theta)= v(\alpha)$. Then $\alpha+ \beta \not \in R(D)$. 
\end{cor}

\begin{proof}
In order to apply Lemma \ref{lem:valcriterion}, pick $\theta \in R(D)$ such that $v(\theta)=v(\alpha)$. Write $\theta = \frac{1}{x_1}+ \ldots + \frac{1}{x_c}$ and assume that $\theta$ cannot be rewritten as a sum of less than $c$ reciprocals. We claim that $v(\frac{1}{x_i}) \geq v(\alpha)$ for every $i$. If $v(\alpha)=0$ this is obvious. If $\alpha$ is an element of minimal nonzero value in $V$, then so is $\theta$. Hence, $\theta \in \m_V \cap R(D)$ and by \cite[Proposition 2.7(3)]{Gu-recomp}, we get $ \frac{1}{x_1}, \ldots,\frac{1}{x_c} \in \m_V \cap R(D) $. This proves the claim. 

By reordering, we can assume that there exists $1 \leq k \leq c$ such that, 
setting $\theta'=\frac{1}{x_1}+\ldots+\frac{1}{x_k}$, $\theta''=\frac{1}{x_{k+1}}+\ldots+\frac{1}{x_c}$, we have 
$v(\frac{1}{x_i}) = v(\alpha)$ for $i \leq k$, $v(\theta') = v(\alpha)$, and $v(\theta'') > v(\alpha)$. 
Now by assumption, we have $v(\alpha + \theta') = v(\alpha)$ and therefore also $v(\alpha + \theta)=v((\alpha + \theta')+\theta'')=v(\alpha + \theta')=v(\alpha)$. 
We conclude by Lemma \ref{lem:valcriterion}.
\end{proof}
 
We adopt now Notation \ref{not:delta}: let $g=g_1^{e_1}g_2^{e_2} \ldots g_t^{e_t} \in D=K[x,y]$ be a homogeneous polynomial, where $g_i$ are pairwise coprime irreducible factors, $t \geq 2$, and $ \deg(g_1^{e_1}) \geq \deg(g_2^{e_2}) \geq \ldots \geq \deg(g_t^{e_t}) $. We set $\tilde{g}= g_2^{e_2} \ldots g_t^{e_t}$, and $$\delta=\delta(g) = \deg(g)-\deg(g_1^{e_1}) = \deg(\tilde{g})$$ is the threshold value of $g$ such that, by Theorem \ref{thm:homfact}, $\frac f g \in \overline{R_H(D)}$ for every $f$ of degree at most $\delta$.

 We provide a sufficient condition for a rational function $\frac{f}{g}$ to be in $\overline{R_H(D)} \setminus R(D)$, and hence also $\frac f g \not \in R_H(D)$, when $\deg(f)=\delta$.

 Recall that if $g \in K[x,y]$ is homogeneous, then $x-uy$ is a linear factor of $g$ (possibly in some finite field extension $L$ of $K$) if and only if $u$ is a root of $g(x,1)$.

 If $u \in L$ is a root of $g_1(x,1)$, where $L$ denotes the splitting field of $g_1$, then $\tilde{g}(u,1) \neq 0$, since we assumed that $g_1$ and $\tilde{g}$ are coprime.
 
 \begin{thm} \label{thm:criteriondelta}
 Let $g$ be as above, suppose $\deg(g_1) \geq 2$, and let $u \in L \setminus K$ be a root of $g_1(x,1)$, where $L$ denotes the splitting field of $g_1$.
 Let $f$ be a homogeneous polynomial of degree $\delta=\delta(g)$, coprime with $g$, and set $\rho= \frac{f(u,1)}{\tilde{g}(u,1)} \in L$. Then, $ \frac{f}{g} \in \overline{R_H(D)} $ and,
if $\rho \not \in K$, then $ \frac{f}{g} \not \in R(D) $.
\end{thm}
 
 \begin{proof}
We immediately see that $\alpha:= \frac{f}{g} \in \overline{R_H(D)} $ by Theorem \ref{thm:homfact}.
Let $\ell= x-uy$ and define the valuation $V=V_{g_1}$ as in Construction \ref{construction1}, such that $v(g_1)=0$, $v(\ell) \geq  0$ and $v(\ell')=-1$ for every other linear form $\ell' \in L[x,y]$ coprime with $\ell$ (including all the linear forms in $K[x,y]$). By Theorem \ref{thm:irrhom}, we know that $V$ is an overring of $R(D)$.

Since $f $ and $\tilde{g}$ are homogeneous and coprime with $g_1$, by Remark \ref{rem:setting1}, we have $v(f)=v(\tilde{g})=-\delta$. Hence, $v(\alpha)=0$.

Assume $\rho \not \in K$. To prove that $\alpha \not \in R(D)$ we will use
Corollary \ref{cor:valcriterion} (setting $\beta=0$). It is then enough to prove that $v(\alpha+\theta)= 0$ for every $\theta = \frac{1}{f_1}+ \ldots + \frac{1}{f_c} \in R(D)$ such that $v(\theta)=v(\frac{1}{f_i})=0$ for every $i$. By Remark \ref{rem:primep_g}, $\p_{g_1}$ is a height one prime of $R(D)$, hence by \cite[Theorem 3.2.7]{nmeGu-recompsurvey} we have $R/\p_{g_1} \cong R(K[g_1])$ and $ v(\frac{1}{f_i})=0 $ if and only if $f_i \in K[g_1]$. Recall also that by Theorem \ref{thm:irrhom}, $L(g_1) \subseteq \mathcal{W}$, where $\mathcal{W}$ is the monomial valuation on $L(x,y)$ defined in Construction \ref{construction1}, such that $V=\mathcal{W} \cap K(x,y)$. Therefore, every nonzero element of $L[g_1]$ has value zero.

Set $\phi= \prod_{i=1}^c f_i$, $\chi = \sum_{i=1}^c \frac{\phi}{f_i}$, noting that both $\phi, \chi \in K[g_1]$, and write
$$ \alpha + \theta= \frac{f \phi +  g_1^{e_1} \tilde{g} \chi }{g \phi}. $$ Since $v(g \phi)=v(\tilde{g})=-\delta$, we need to show that also the numerator of the above fraction has value equal to $-\delta$. 

We can write $f = \sum_{i=0}^{\delta} u_i x^i y^{\delta-i}$, $\tilde{g} = \sum_{i=0}^{\delta} s_i x^i y^{\delta-i}$ with $u_i,s_i \in K$.
Using the identity $x= \ell+uy$, the numerator of the above fraction can be rewritten as
\begin{gather*} h:= \sum_{i=0}^{\delta}  (\ell+uy)^i y^{\delta-i} (u_i\phi + s_i g_1^{e_1}\chi) = y^{\delta} \left( \phi \sum_{i=0}^{\delta} u_i u^i + g_1^{e_1}\chi \sum_{i=0}^{\delta} s_i u^i \right) + \psi = \\ 
 =y^{\delta} \left[ \phi f(u,1) + g_1^{e_1}\chi \tilde{g}(u,1) \right] + \psi, 
\end{gather*}
where $\psi$ is an $L[g_1]$-linear combination of the elements $\ell^i y^{\delta-i} $ ($1 \leq i \leq \delta$). 

By definition of $V$, we have $v(y^{\delta}) < v(\ell^i y^{\delta-i}) $ for every $1 \leq i \leq \delta$, hence $v(y^{\delta})< v(\psi)$. Moreover, every element of $L[g_1]$ has value zero, implying that $v(h)=v(y^{\delta})= -\delta$ if and only if the term $ \phi f(u,1) + g_1^{e_1}\chi \tilde{g}(u,1) $ is nonzero. Otherwise $v(h) > -\delta$ and $v(\alpha + \theta) >0$.

Now, if $ \phi f(u,1) + g_1^{e_1}\chi \tilde{g}(u,1) =0$, we would have $ \rho= \frac{f(u,1)}{\tilde{g}(u,1)} \in K(g_1) \cap L =K  $, finding a contradiction and concluding the proof.
\end{proof}

 \begin{cor}
\label{cor:delta1}
Let $g \in D=K[x,y]$ be a homogeneous irreducible polynomial of degree $\geq 2$. Let $\ell_1, \ell_2$ be two coprime linear forms in $D$. Then $ \frac{\ell_1}{g \ell_2} \in \overline{R_H(D)} \setminus R(D). $
\end{cor}

\begin{proof}
Without loss of generality, say $\ell_1=x, \ell_2 = y$.
We have $\delta(g y) =1$ and $\deg(x)=1$. Applying Theorem \ref{thm:criteriondelta}, since $ \frac{x(u,1)}{y(u,1)}= u \in L \setminus K$, we get the desired result.
\end{proof}

\begin{example}
Set $R=R(K[x,y])$.
We can apply Theorem \ref{thm:homfact} and Theorem \ref{thm:criteriondelta} to compute the factroids $G(g), G_{\overline{R}}(g)$ in some low degree cases:
\begin{itemize}
\item Let $g=g_1x$ where $g_1$ is irreducible of degree $\geq 2$. Then $G_{\overline{R}}(g) = \langle 1,x,y,g_1,g \rangle_K$ and, by Corollary \ref{cor:delta1}, $G(g)=\langle 1,x,g_1,g \rangle_K = F(g).$ 
\item Let $g=g_1g_2$ where $g_1, g_2$ are two coprime irreducible polynomials of degree 2. We claim that $G_{\overline{R}}(g) = \langle 1,x,y,x^2, xy, y^2,g \rangle_K$, $G(g)=\langle 1,x,y,g_1,g_2,g \rangle_K $, while clearly $ F(g)= \langle 1,g_1,g_2,g \rangle_K.$ Indeed, since $\delta(g)=2$, by Theorem \ref{thm:homfact} every polynomial of degree at most 2 is in $G_{\overline{R}}(g)$. Suppose $f \in G_{\overline{R}}(g)$ and $\deg(f)>2$.
If $\deg(f)=4$, by \cite[Lemma 3.3.2]{nmeGu-recompsurvey}, we must have $f_h=g$ and $f-g \in G_{\overline{R}}(g) \cap \bigoplus_{i=0}^3 D_i$.
If $f$ is homogeneous of degree $3$, by Theorem \ref{thm:homfact}, $g_1$ must divide $f$, but then we would have $\deg(f g_1^{-1})=1$ and $f g_1^{-1} \in G_{\overline{R}}(g_2)$, contradicting the fact that $G_{\overline{R}}(g_2) = \langle 1, g_2 \rangle_K $ by Remark \ref{rem:primep_g}. All these facts show that $G_{\overline{R}}(g) = \langle 1,x,y,x^2, xy, y^2,g \rangle_K$.

To compute $G(g)$ note that, if $f$ is homogeneous of degree 2, $u$ is a root of $g_1$, and $\rho = \frac{f(u,1)}{g_2(u,1)} \in K$, then $f-\rho g_2 \in K[x,y]$ and, since
$(f-\rho g_2)(u,1)=0$, it has to be divisible by $g_1$. 
 But $\deg(f-\rho g_2) \leq 2$, thus $ f-\rho g_2 = \lambda g_1 $ for some $\lambda \in K$, implying that $f$ is a $K$-linear combination of $g_1,g_2$. It follows that if $f \not \in \langle g_1, g_2 \rangle_K$, then $f \not \in G(g)$. Moreover, since $g_1, g_2$ are coprime, irreducible, and homogeneous of the same degree, they have a $K$-linear combination divisible by $x$ and another one divisible by $y$, yielding $x,y \in G(g_1g_2)$ since the latter is a factroid.
\end{itemize}
\end{example}

We can now show that $R_W(D)$ is not integrally closed, if $W $ contains $x,y$ and some homogeneous irreducible non-linear polynomial.

\begin{thm}
\label{thm:RWnotic}
Let $W \subseteq D=K[x,y]$ be a saturated multiplicatively closed set containing $x,y,g$, where $g$ is an irreducible homogeneous polynomial of degree $\geq 2$. Then, $R_W(D)$ is not integrally closed.
\end{thm}

\begin{proof}
Let $\alpha=\frac{y}{xg}$ and consider the ring $A=K[\frac{1}{x},\frac{1}{y},\frac{1}{g}] \subseteq R_W(D)$. We want to show that $\alpha \in \overline{A} \setminus R(D)$, so that in particular $\alpha \in \overline{R_W(D)} \setminus R_W(D)$.
By Corollary \ref{cor:delta1}, $\alpha \not \in R(D)$.

To show that $\alpha$ is integral over $A$, after rescaling $g$ by a constant, write $g= \sum_{i=0}^{d-1} u_i x^{d-i}y^i + y^d$ with $u_i \in K$ and $d\geq 2$, and let $I=(\frac{1}{x},\frac{1}{y})^{d-1}$, as an ideal of the ring $A$. To prove that $\alpha$ is integral over $A$ we show that $\alpha I \subseteq I. $
For $i = 1, \ldots, d-1$, we easily see that $ \alpha \cdot \frac{1}{x^{d-1-i}y^i} = \frac{1}{x^{d-i}y^{i-1}g} \in I. $
Furthermore, we have $$ \alpha \cdot \frac{1}{x^{d-1}} = \frac{y}{x^dg}= \frac{1}{x^dy^{d-1}}-\frac{1}{g}\frac{(g-y^d)}{x^{d}y^{d-1}}, $$ and this term is in $I$ since $g-y^d = \sum_{i=0}^{d-1} u_i x^{d-i}y^i$, hence $\frac{(g-y^d)}{x^{d}y^{d-1}} = \sum_{i=0}^{d-1} \frac{u_i}{x^iy^{d-1-i}} \in I $.
\end{proof}

\begin{cor}
\label{cor:intclosediffalgclosed}
Let $D=K[x,y]$. Then, $R_H(D)$ is integrally closed if and only if $K$ is algebraically closed.
\end{cor}

\begin{proof}
    If $K$ is algebraically closed, then $R_H(D)=R_{\mathcal{L}}(D)$ is integrally closed by Theorem \ref{thm:normality}. If $K$ is not algebraically closed, $D$ contains some homogeneous non-linear irreducible polynomial. Thus, $R_H(D)$ is not integrally closed by Theorem \ref{thm:RWnotic}.
\end{proof}

We now want to improve the result of Theorem \ref{thm:criteriondelta}, studying the case where the degree of $f$ is smaller than the threshold $\delta(g)$. Adding the extra assumption that the field $K$ is infinite, this will provide
an algorithmic characterization of the elements of $R_H(D)$.
We start with some useful observations.
 
 \begin{rem}
\label{rem:deltalinear}
If $g$ is a product of linear forms, by Theorem \ref{Gproductlinearforms}, we have $G_{\overline{R(D)}}(g)=G(g)=F(g)$. Hence, by Theorem \ref{thm:homfact}, if $f \in D$ is any polynomial such that $\deg(f) \leq \delta(g)$, then $\frac{f}{g} \in \overline{R_{H}(D)} \subseteq \overline{R(D)}$, therefore $f \in F(g)$ and, by Corollary \ref{cor:Whomogeneous}, $\frac{f}{g} \in R_{\mathcal{L}}(D)\subseteq R_{H}(D)$.
\end{rem}

 \begin{rem}
\label{rem:delta01}
Let $g=g_1^{e_1} \tilde{g}$ be as in Theorem \ref{thm:criteriondelta}. If $g_1$ is linear, suppose without loss of generality that $g_1$ is coprime with $ y$ and set $g_1 =x-uy$.
 If $g_1$ is not linear, let as before $\ell=x-uy$ be a linear form dividing $g_1$ in some extension $L[x,y]$.
Let $f$ be a homogeneous polynomial coprime with $g$.
 Suppose $ \deg(f)=\deg(\tilde{g})=\delta$ and $\rho= \frac{f(u,1)}{\tilde{g}(u,1)} \in K$ (which is always true if $g_1 $ is linear since in this case $u \in K$). Observe that $\rho$ is nonzero since the condition $f(u,1)=0$ is equivalent to having $g_1$ dividing $f$.
Then write
$$ \frac{f}{g} - \frac{1}{g_1^{e_1} \rho^{-1}} = \frac{f \rho^{-1}-\tilde{g}}{g \rho^{-1}}. $$ The numerator of the latter fraction is homogeneous of degree $\delta$ and $(f \rho^{-1}-\tilde{g})(u,1)=0$, hence it is divisible by $g_1$. We can then divide both numerator and denominator by $g_1$ showing that there exist homogeneous polynomials $\phi, \gamma$ such that $\deg(\phi)< \deg(f)$, $\deg(\gamma)< \deg(g)$, and $\frac{f}{g} - \frac{\phi}{\gamma} \in R_H(D)$. Explicitly, we have $\phi=(f \rho^{-1}-\tilde{g}) g_1^{-1} $, $\gamma=g_1^{e_1-1} \tilde{g}$ and $\delta(\gamma) \geq \delta(g)- \deg(g_1)  = \deg(\phi)$. Thus $\deg(\phi) \leq \delta(\gamma)$.
\end{rem}

The next result is probably a well-known fact, proved using  Lagrange interpolation.

\begin{lemma}
    \label{lem:trick} 
    Let $K$ be a field and let $u$ be an element algebraic over $K$ of degree $ d$. For $c$ distinct elements $a_1, \ldots,a_c \in K$, where $c\leq d$, set $\phi_i = \prod_{j \neq i} (u-a_j)$.
    Then, the elements $ \phi_1, \ldots, \phi_c \in K(u)$ are linearly independent over $K$.
\end{lemma}

\begin{proof}
Let $z$ be an indeterminate over $K$ and denote by $K[z]_{<d}$ the set of all polynomials in $K[z]$ of degree smaller than $d$. For $i=1, \ldots, c$, set $\Phi_i=\prod_{j \neq i} (z-a_j)$.
Since $u$ is algebraic of degree $d$, $K[z]_{<d}$ can be naturally embedded in $K(u)$ such that the image of $\Phi_i$ with respect to this embedding is $\phi_i$. It is enough then to show that the polynomials 
$ \Phi_1, \ldots, \Phi_c$ are linearly independent over $K$. But this follows by Lagrange interpolation since $a_1, \ldots,a_c$ are distinct and for every $i,j$, $\Phi_i(a_i)\neq 0$ and  $\Phi_i(a_j)=0$ for $i\neq j$. 
\end{proof}

 \begin{prop}
 \label{prop:criteriondelta1}
 Suppose the field $K$ is infinite and adopt Notation \ref{not:delta}. 
 Let $g=g_1^{e_1} \tilde{g}$ be a homogeneous polynomial and set $d:=\deg(g_1)$. Let $f$ be a non-constant homogeneous polynomial of degree $\delta(g)-1$ that is coprime with $g$. Then, there exist two homogeneous polynomials $\phi, \gamma$ such that $\deg(\phi)= \deg(f)$, $\deg(\gamma)= \deg(g)$, $\deg(\phi) < \delta(\gamma)$,
 $\frac{f}{g} - \frac{\phi}{\gamma} \in R_H(D)$, and $\gamma=g_1^{e_1-1} \tilde{g} \psi$, where $\psi$ is a squarefree product of $d$ linear forms, all coprime with $g$.
\end{prop}

\begin{proof}
Consider first the case $d=1$. Since $K$ is infinite, up to a linear change of variables, we can assume that $g_1=x$ and $y$ is coprime with $g$.
We can then
find a nonzero $\nu \in K$ such that $\nu fy-\tilde{g} $ is homogeneous of degree $\delta$ and divisible by $x$.
 Write
$$ \frac{f}{g} - \frac{1}{g_1^{e_1} y \nu} = \frac{\nu f y-\tilde{g}}{g y \nu}. $$
Then we divide both numerator and denominator of the latter fraction by $g_1=x$ and set $ \phi= x^{-1} (\nu f y-\tilde{g}) $, $\gamma= x^{-1} g y \nu$.
Clearly we have $\deg(\phi)= \deg(f)$, $\deg(\gamma)= \deg(g)$, $\frac{f}{g} - \frac{\phi}{\gamma} = \frac{1}{g_1^{e_1} y \nu} \in R_H(D)$.
By definition of $\gamma$, we also get either $\delta(\gamma)=\delta(g)$ or $\delta(\gamma)= \deg(g) - \deg(g_2^{e_2})\geq \delta(g)$. Thus, $\delta(\gamma) > \deg(\phi)$.

If $d \geq 2$, as previously in this section, let $u \in L \setminus K$ be a root of $g_1(x,1)$, where $L$ denotes the splitting field of $g_1$.
By the assumption on $K$, we can find $d$ pairwise non-proportional linear forms $\ell_1, \ldots, \ell_d \in K[x,y]$, all coprime with $g$. Set $\psi=\prod_{i=1}^d \ell_i$ and $\psi_i= \frac{\psi}{\ell_i}$.
For some $\alpha_1, \ldots, \alpha_d \in K$, write
$$ \frac{f}{\tilde{g}} - \sum_{i=1}^d \alpha_i \frac{1}{\ell_i} = \frac{f \psi - \tilde{g} \sum_{i=1}^d \alpha_i \psi_i}{\tilde{g}\psi}.  $$ 
Notice that the polynomial in the numerator, which we call $h$, is homogeneous of degree $\delta-1+d.$ We want to show that there exist $\alpha_1, \ldots, \alpha_d \in K$ such that $h$ is divisible by $g_1$, which is equivalent to saying  that $h(u,1)=0 $. 

Since by assumption $f$, $\psi$, $\tilde{g}$ are all coprime with $g_1$, we have that $\rho:=\frac{(f \psi)(u,1)}{\tilde{g}(u,1)}$ is a nonzero element of $K(u)$.
We know that $g_1(x,1)$ is the minimal polynomial of $u$ over $K$, hence a
$K$-basis of $K(u)$ is given by $1, u, u^2, \ldots, u^{d-1}$ and $K(u)$ has dimension $d$ as a $K$-vector space.

Now, if we show that the elements $\psi_1(u,1), \ldots, \psi_d(u,1) \in K(u)$ are $K$-linearly independent, they will have to form a basis of $K(u)$ over $K$, and we can therefore choose $\alpha_1, \ldots, \alpha_d \in K$ such that $ \sum_{i=1}^d \alpha_i \psi_i(u,1) = \rho $, yielding $h(u,1)=0$ for this choice of elements $\alpha_i$.

To show that $\psi_1(u,1), \ldots, \psi_d(u,1)$ are $K$-linearly independent, we can assume without loss of generality that all the linear forms $\ell_i$ are different from $y$ and write $\ell_i=x+a_iy$ for distinct $a_i \in K$. Thus $\ell_i(u)=u+a_i$ and we obtain the linear independence of $\psi_1(u,1), \ldots, \psi_d(u,1)$ applying Lemma \ref{lem:trick}.

At this point we can write $h=g_1 \phi$ and, dividing the previous equation by $g_1^{e_1}$, we obtain 
$$ \frac{f}{g} - \sum_{i=1}^d \alpha_i \frac{1}{g_1^{e_1}\ell_i} = \frac{\phi}{g_1^{e_1-1}\tilde{g}\psi}. $$ Set $\gamma =g_1^{e_1-1}\tilde{g}\psi $ and observe that $\deg(\phi)=\deg(f)< \delta(g) \leq \delta(\gamma)$. In this way we have found the two
requested homogeneous polynomials $\phi, \gamma$. 
\end{proof}

 \begin{thm}
 \label{thm:membership1}
 Suppose the field $K$  is infinite and adopt Notation \ref{not:delta}. 
 Let $g=g_1^{e_1} \tilde{g}$ be a homogeneous polynomial and 
 let $f$ be any polynomial such that $\deg(f)< \delta(g)$. Then, $ \frac{f}{g} \in R_H(D) \subseteq R(D) $.
\end{thm}

\begin{proof}
Set $\delta:=\delta(g).$
It is enough to prove this theorem for any homogeneous polynomial $f$ such that $\deg(f)< \delta(g)$. This is clear if $f$ is constant.  By Lemma \ref{lem:gcddelta}, we can also assume $f$ and $g$ to be coprime. Define $c(g):=\deg(g_1^{e_1})$ and let $m(g):=m \leq t$ be the largest integer such that $$c(g)=\deg(g_1^{e_1})= \deg(g_2^{e_2}) = \ldots = \deg(g_m^{e_m}).$$
We work by induction on the pairs $(c(g),m(g))$, ordering them lexicographically. If $c(g)=1$, then $g$ must be a product of linear forms and the result follows by Remark \ref{rem:deltalinear}.

Suppose $c(g) \geq 2$ and observe that clearly, if for some polynomials $\phi, \gamma \in D$, we have $\frac{f}{g} - \frac{\phi}{\gamma} \in R_H(D)$, then $ \frac{f}{g} \in R_H(D) $ if and only if $ \frac{\phi}{\gamma} \in R_H(D) $.

We apply now the following procedure: 
\begin{itemize}
\item If $\deg(f) = a < \delta-1$, since $K$ is infinite we can find a homogeneous polynomial $h$ such that $\deg(h)=\delta-1-a$ and $h$ is coprime with $g$. Thus to show $\frac{f}{g} \in R_H(D)$, we can show $\frac{fh}{g} \in R_H(D)  $, since $\frac{f}{g} = \frac{1}{h}\frac{fh}{g}.$ So, in this case we replace $f$ by $fh$ to get $\deg(f)=\delta-1$ (of course $fh$ is still coprime with $g$ by the choice of $h$).
\item If $\deg(f) = \delta-1$, we apply Proposition \ref{prop:criteriondelta1} to find homogeneous polynomials $\phi, \gamma$ such that $\frac{f}{g} - \frac{\phi}{\gamma} \in R_H(D)$, 
$\deg(\phi)< \delta(\gamma)$,
and where $\gamma= g_{1}^{e_1-1} \tilde{g}\psi$ with $\psi$ a squarefree product of $d=\deg(g_1)$  linear forms,  all coprime with $g$. 
\end{itemize}
For the polynomial $\gamma$ obtained in this way, we have that $c(\gamma) \leq c(g)$ and equality holds if and only if $\deg(g_1^{e_1})= \deg(g_2^{e_2})$.
 Thus, either $c(\gamma)< c(g)$ or, if $c(\gamma)=c(g)$, we have $m(\gamma)< m(g)$. The inductive hypothesis yields $ \frac{\phi}{\gamma} \in R_H(D) $, hence $ \frac{f}{g} \in R_H(D) $ as well. 
\end{proof}

Before describing a complete algorithmic characterization of the rational functions $\frac{f}{g} \in R_H(D)$, we need another lemma that slightly improves the result of Theorem \ref{thm:criteriondelta}, repeating part of its proof.

\begin{lemma}
\label{lem:lastcase}
Let $g=g_1^{e_1} \tilde{g}$ be a homogeneous polynomial. Suppose $\deg(g_1) \geq 2$ and let $u \in L \setminus K$ be a root of $g_1(x,1)$, where $L$ denotes the splitting field of $g_1$.
Set $\delta:=\delta(g)$ and let $f =\sum_{j=\delta}^{\deg(f)} f_j$ where $f_j$ is the homogeneous component of degree $j$. 
Suppose that $f$ and $g$ are coprime, $ \frac{f-f_{\delta}}{g} \in \overline{R_H(D)} $, and $\rho:=\frac{f_{\delta}(u,1)}{\tilde{g}(u,1)} \not \in K$.
Then $ \frac{f}{g} \not \in R(D). $
\end{lemma}

\begin{proof}
Write $f_j = g_1^{a_j} h_j$ with $ h_j$ homogeneous and coprime with $g_1$
and let $v=v_{g_1}$. By Remark \ref{rem:setting1}, we have $v(f)=\min \{ v(f_j) \}$. Since $ \frac{f}{g} \in \overline{R_H(D)}$ (as $\frac {f_\delta} g \in \overline{R_H(D)}$ by Theorem~\ref{thm:homfact}), 
for every $j$ we must have $$ -\deg(h_j)=v(h_j)=v(f_j)\geq v(g)=-\deg(\tilde{g})=-\delta, $$ yielding $\deg(h_j) \leq \delta$.
This shows that $a_j >0$ for every 
$j > \delta$ and, since we want $f$ coprime with $g$, implies that $f_{\delta}=h_{\delta}$ and $v(f_{\delta})=v(g)$. 

Let $\Lambda=\{ j \in \{ \delta, \ldots, \deg(f) \} \, : \, v(f_j) > v(g) \}$, $\beta = \frac{\sum_{j\in \Lambda} f_j}{g}$, and $\alpha= \frac{\sum_{j \not \in \Lambda} f_j}{g}$. Observe that $v(\alpha)=0$, $v(\beta)>0$. By Corollary \ref{cor:valcriterion}, we obtain the thesis if we show that $v(\alpha+\theta)= 0$ for every $\theta = \frac{1}{q_1}+ \ldots + \frac{1}{q_c} \in R(D)$ such that $v(\theta)=v(\frac{1}{ q_i})=0$ for every $i$. Hence, up to modifying $f$ by removing the homogeneous components of $f$ that are part of $\beta$, we can reduce to the case $\beta=0$ and $v(f_j)=v(g)$ for every $j$, yielding
 $\deg(h_j)=\delta $ for every $j$. This also implies that the exponents $a_j$ are all distinct.
 
  Following the same argument in the proof of Theorem \ref{thm:criteriondelta}, we can assume $q_1, \ldots, q_c \in K[g_1]$ and get that, if $v(\alpha+\theta) > 0$, then we must have
  $$ \Psi= \sum_{j> \delta} g_1^{a_j} \left( \frac{h_j(u,1)}{\tilde{g}(u,1)} \right) + \frac{f_{\delta}(u,1)}{\tilde{g}(u,1)} \in K(g_1). $$ But clearly $\Psi \in L[g_1]$, hence $\Psi \in L[g_1] \cap K(g_1) = K[g_1]$. Thus the constant term of $\Psi$ (seen as a polynomial in the variable $g_1$) has to be in $K$. But this term is $\rho=\frac{f_{\delta}(u,1)}{\tilde{g}(u,1)}$ and this is a contradiction. It follows that  
  $v(\alpha+\theta) = 0$, concluding the proof.
\end{proof}

 \begin{rem}
\label{rem:algoritmH}
Assume $K$ is infinite. The following procedure decides, for coprime $f,g \in D$ with $g$ homogeneous, whether $\frac fg \in R_H(D)$; moreover, whenever the answer is NO, it shows that $\frac fg \notin R(D)$. At each step, $\frac fg$ is either decided, or replaced by a fraction that is equal to it or differs from it by an element of $R_H(D)$. So the new fraction lies in $R_H(D)$ (resp.\ $R(D)$) if and only if the old one does.
\begin{itemize}
\item[(0)] Divide $f$ and $g$ by their GCD, which is homogeneous. If $\deg(f) > \deg(g)$, the answer is NO, since $\frac fg \notin \overline{R(D)}$ by Corollary~\ref{cor:intersectionR_H1}. If $g$ is constant, then so is $f$, and the answer is YES. If $g = g_1^{e_1}$ (that is, $t = 1$), then by Remark~\ref{rem:setting2} the answer is YES if $f \in F(g)$, and otherwise it is NO and $\frac fg \notin \overline{R(D)}$. If $t \geq 2$, set $\delta := \delta(g)$ and go to (1).
\item[(1)] If $\deg(f) < \delta$, the answer is YES by Theorem~\ref{thm:membership1}. Otherwise, let $f_{<\delta}$ be the sum of the homogeneous components of $f$ of degree less than $\delta$. Since $\frac{f_{<\delta}}{g} \in R_H(D)$ by Theorem~\ref{thm:membership1}, replace $f$ by $f - f_{<\delta}$. If $f$ and $g$ are no longer coprime, return to (0); otherwise go to (2).
\item[(2)] Now $f = \sum_{j=\delta}^{\deg(f)} f_j$, with $f_j$ homogeneous of degree $j$. After a linear change of variables, assume $y \nmid g_1$, and let $u$ be a root of $g_1(x,1)$; thus $u \in K$ if $g_1$ is linear.
\begin{itemize}
\item[(a)] If $g_1 \nmid f - f_\delta$, the answer is NO. Indeed, by Theorem~\ref{thm:homfact}, $\frac{f-f_\delta}{g} \notin V_{g_1}$ while $\frac{f_\delta}{g} \in \overline{R_H(D)} \subseteq V_{g_1}$, so $\frac fg \notin V_{g_1} \supseteq R(D)$.
\item[(b)] Otherwise, $g_1 \nmid f_\delta$ because $f$ and $g$ are coprime, so $f_\delta \neq 0$. Set $\rho := \frac{f_\delta(u,1)}{\tilde g(u,1)}$. If $\rho \notin K$ (which forces $\deg(g_1) \geq 2$), the answer is NO. Indeed, if $\frac{f - f_\delta}{g} \in \overline{R_H(D)}$, then $\frac fg \notin R(D)$ by Lemma~\ref{lem:lastcase}. If not, then $\frac fg \notin \overline{R_H(D)}$, because $\frac{f_\delta}{g} \in \overline{R_H(D)}$, and hence $\frac fg \notin \overline{R(D)}$ by Corollary~\ref{cor:intersectionR_H1}.
\item[(c)] If $\rho \in K$, then $\rho \neq 0$ and, as in Remark~\ref{rem:delta01}, $g_1$ divides $f_\delta - \rho\tilde g$, hence also $f - \rho \tilde g$. Moreover, $\frac fg - \frac{\rho}{g_1^{e_1}} = \frac{f - \rho\tilde g}{g}$, with $\frac{\rho}{g_1^{e_1}} \in R_H(D)$. Replace $f, g$ by $\frac{f - \rho\tilde g}{g_1}, \frac{g}{g_1}$ and return to (0).
\end{itemize}
\end{itemize}
Every return to (0) leads to a strict decrease of $\deg(g)$: directly in (c), and through the GCD reduction in (0) when coming from (1). Hence the procedure terminates. 
\end{rem}

\begin{cor}
\label{cor:R(D)homogeneous}
Let $K$ be an infinite field and let $f,g \in D=K[x,y]$ be coprime polynomials. The following conditions are equivalent:
\begin{enumerate}
    \item[(1)] $\frac f g \in R_H(D)$.
    \item[(2)] $\frac f g \in R(D)$ and $g$ is homogeneous.
\end{enumerate}
\end{cor}

\begin{proof}
   It follows immediately by Lemma \ref{lemw1} and by the algorithmic characterization of the elements of $R_H(D)$ given in Remark \ref{rem:algoritmH}.
\end{proof}

\section{The elements of $R_H(D)$ over finite fields} \label{sec:RHfinitefield}

We show now that the result of Theorem \ref{thm:membership1} does not hold over finite fields. The general description of all the elements of $R_H(D)$ if $K$ is finite seems to be much more complicated and we leave it open.

Let $K$ be a field and let $u$ be an algebraic element over $K$ of degree $d$. 
Denote by $\Omega_{K,u}$ the $K$-vector subspace of $K(u)$ generated by $1$ and by all the elements of the form $ \frac{1}{u+a} $ for $a \in K$. This space is of some interest only in the case of finite fields.

\begin{lemma}
\label{lem:finitespace}
The following conditions are equivalent:
\begin{itemize}
\item[(1)] $|K| \geq d-1$.
\item[(2)] $\Omega_{K,u} = K(u)$.
\item[(3)] $u \in \Omega_{K,u}$.
\end{itemize}
\end{lemma}

\begin{proof}
For $(1) \to (2)$, if $a_1, \ldots, a_{d-1}$ are distinct elements of $K$, we get that the elements $1, \frac{1}{u+a_1}, \ldots, \frac{1}{u+a_{d-1}}$ are $K$-linearly independent. Indeed, multiplying all these elements by $\phi:=\prod_{i=1}^{d-1} (u+a_i)$, we find the set of elements $\phi, \phi_1, \ldots, \phi_{d-1}$, where $\phi_i= \frac{\phi}{u+a_i}$. The elements $ \phi_1, \ldots, \phi_{d-1} $ are $K$-linearly independent by Lemma \ref{lem:trick}. Since the maximal power of $u$ in each $\phi_i$ is $d-2$ and in $\phi$ is $d-1$, we get that also $\phi$ is linearly independent from the set $ \lbrace \phi_1, \ldots, \phi_{d-1} \rbrace $. Since $\dim_K K(u)=d$, this implies $\Omega_{K,u} = K(u)$.

The implication $(2) \to (3)$ is obvious.

For $(3) \to (1)$, suppose $K=\{a_1,\ldots, a_s \}$ with $s < d-1$. Then, if $u \in \Omega_{K,u}$, we can write $u$ as a $K$-linear combination of $1$ and elements of the form $ \frac{1}{u+a_i} $. Clearing the denominators of this equation, we would get that $u$ satisfies an algebraic equation over $K$ of a certain degree $t $ with $t \leq s+1 < d$. This is a contradiction.
\end{proof}

 \begin{thm}
 \label{thm:membership2finite}
 Adopt Notation \ref{not:delta} and let $g=g_1 \tilde{g} \in D=K[x,y]$ be a homogeneous polynomial such that $\deg(g_1) \geq 2$. Let $u \in L \setminus K$ be a root of $g_1(x,1)$, where $L$ denotes the splitting field of $g_1$.
Let $f$ be a homogeneous polynomial of degree $\delta(g)-1$, coprime with $g$, and set $\rho= \frac{f(u,1)}{\tilde{g}(u,1)} \in K(u)$. Then,
if $\rho \not \in \Omega_{K,u}$, we have $ \frac{f}{g} \not \in R(D) $.
\end{thm}

\begin{proof}
The proof uses the same idea as the proof of Theorem \ref{thm:criteriondelta}.
Let $\alpha:= \frac f g $,
 $\ell= x-uy$ and define the valuation $v=v_{g_1}$ such that $v(g_1)=0$, $v(\ell) \geq 0$ and $v(\ell')=-1$ for every other linear form $\ell' \in L[x,y]$ coprime with $\ell$. 
Observe that $v(\alpha) = 1$.

To prove that $\alpha \not \in R(D)$ we can use again
Corollary \ref{cor:valcriterion} (we can do it since $V_{g_1}$ is a DVR and $v(\alpha) = 1$), but this time we are required to prove that $v(\alpha+\theta)= 1$ for every $\theta = \frac{1}{f_1}+ \ldots + \frac{1}{f_c} \in R(D)$ such that $v(\theta)=v(\frac{1}{f_i})=1$ for every $i$.
By construction of $v_{g_1}$, since $\deg(g_1)\geq 2$, we have that for an element $f \in K[x,y]$, $v(\frac 1 f)=1$ if and only if $f $ is in the $K[g_1]$-module $K[g_1] + x K[g_1] + y K[g_1]$ but is not in $ K[g_1]$.
For every $i$, we can write $f_i=f_{0i} + x f_{1i} + y f_{2i} = f_{0i} + \ell f_{1i} + y (u  f_{1i}+ f_{2i})$ with $f_{ji} \in K[g_1]$ and $f_{1i}, f_{2i}$ not both zero. Set $h_i=uf_{1i}+f_{2i} \in K(u)[g_1]$ and $h=\prod_{i=1}^c h_i$. Notice that $h$ is nonzero since $u \not \in K$. For arbitrary elements of $K(u)[g_1]$ denote by $\deg_{g_1}$ their degree as a polynomial in the variable $g_1$. Let $r_i=\deg_{g_1}(h_i)$ for each $i$. By reordering the elements $h_i$, we may assume that $r_1 \leq r_2 \leq \ldots \leq r_c$.

As in the proof of Theorem \ref{thm:criteriondelta}, we write $\alpha+\theta$ as fraction with common denominator and obtain that $v(\alpha+\theta)> 1$ if and only if the coefficient of the largest power of $y$ is zero. In this case this coefficient is $$ f(u,1) h + g_1 \tilde{g}(u,1) \sum_{i=1}^c \frac{h}{h_i}.  $$ 
If this coefficient is zero, we get $\Psi:= \rho h + g_1 \sum_{i=1}^c \frac{h}{h_i}=0$ and hence $ \frac{\rho}{g_1} = -\sum_{i=1}^c \frac{1}{h_i}$. We look at $ \frac{\rho}{g_1} $ as an element of value $1$ in the DVR $ K(u)[g_1^{-1}]_{(g_1^{-1})}$.
For $\phi \in K(u)[g_1]$, the value of its reciprocal $\frac 1 \phi $ with respect to the valuation of this DVR is just $\deg_{g_1}(\phi)$ \cite[Theorem 2.10 and Example 2.14]{nme-Euclidean}.

If for some $s \geq 1$, $r_1= \ldots = r_s =0$, then $ \sum_{i=1}^s \frac 1 h_i \in K(u) \cap (g_1^{-1})K(u)[g_1^{-1}]_{(g_1^{-1})} = \{ 0 \} $. Thus, we can remove all the $h_i$ of zero $g_1$-degree and  reduce to the case where $ r_i \geq 1 $ for every $i$. Clearly we must also have $r_1=1$, otherwise the value of $ \frac{\rho}{g_1}$ would be strictly larger than $1$.
From the structure of the $h_i$'s described above, we can write $h_i = (a_i + ub_i)g_1^{r_i} + h_i'$ where $\deg_{g_1}(h_i')< r_i$ and $a_i,b_i \in K$, not both zero. Let $r=\sum_{i=1}^c r_i$.

Now we show that we can also reduce to the case where $r_i=1$ for every $i$. Indeed, if there exists $s >1$ such that $r_s >1$, let $s$ be the first such index. We write $\hat{h}=\prod_{i=1}^{s-1} h_i$ and
$$ \Psi= \left(\prod_{i=s}^c h_i\right) \left( \rho \hat{h} + g_1 \sum_{i=1}^{s-1} \frac{\hat{h}}{h_i} \right) + g_1 \sum_{i=s}^c \frac{h}{h_i}.  $$
Let $\lambda_1$ be the leading coefficient of $ \prod_{i=s}^c h_i $ (as a polynomial in $g_1$) and $\lambda_2$ be the coefficient of $g_1^{\deg_{g_1}(\hat{h})}$ in the polynomial $\rho \hat{h} + g_1 \sum_{i=1}^{s-1} \frac{\hat{h}}{h_i}$. Observing that for $j < s$, $\deg_{g_1}(g_1 \frac{h}{h_j})= \deg_{g_1} (\rho h) = r$ and
$  \deg_{g_1}( g_1 \sum_{i=s}^c \frac{h}{h_i}) < r $, we obtain that the coefficient of $g_1^r$ in $\Psi$ is $\lambda_1 \cdot \lambda_2$. But $\lambda_1 \neq 0$, thus assuming $\Psi =0$, we must have $ \lambda_2 =0$. If $r_i=1$ for every $i$, then $\lambda_2$ is simply the  coefficient of $g_1^r$ in $\Psi$, so it must be zero as well.  Therefore, up to possibly replacing $c$ by a smaller natural number, we reduce to the case $r_i=1$ for every $i$ and obtain 
$$ 0=\lambda_2 = \rho \prod_{i=1}^c (a_i + ub_i) + \sum_{i=1}^c \prod_{j \neq i} (a_j + ub_j).  $$
But $a_i,b_i \in K$ and this implies $\rho = -\sum_{i=1}^c \frac{1}{a_i + ub_i} \in \Omega_{K,u}, $ which is a contradiction.
It follows that $v(\alpha+\theta)=1$ and $\alpha \not \in R(D)$ by Corollary \ref{cor:valcriterion}.
\end{proof}

\begin{cor}\label{cor:thresholdfails}
Let $K$ be a finite field.  Then there exist homogeneous polynomials $f,g \in K[x,y]$ with $\deg (f) < \delta(g)$ and $\frac fg \notin R(D)$.
\end{cor}

\begin{proof}
Let $s = |K|$.  Let $g_1$ be an irreducible homogeneous polynomial in $K[x,y]$ of degree $d \geq s+2$. Set $f=x$ and $g=g_1y^2$. Then $\deg(f)=1=\delta(g)-1$ but $\frac f g \not \in R(D)$ by Theorem~\ref{thm:membership2finite}, since $\rho=\frac{f(u,1)}{\tilde{g}(u,1)} = u$ and $u \not \in \Omega_{K,u}$ by Lemma \ref{lem:finitespace}.
\end{proof}

\section*{AI Declaration}
We wrote a complete draft of this paper with no input from AI. We then asked Claude Opus 5.5 to check the grammar and look for gaps in the proofs. Besides many cosmetic issues and overly vague statements, it found a few statements that were incorrect as written; we corrected these, adding hypotheses where needed and removing one remark. Some passages are the AI's revisions of our original text, most notably the 
procedure in Remark~\ref{rem:algoritmH}. (We also consulted with the AI on this declaration and used some of its suggested wording here.) We take full responsibility for everything in this article.

\providecommand{\bysame}{\leavevmode\hbox to3em{\hrulefill}\thinspace}
\providecommand{\MR}{\relax\ifhmode\unskip\space\fi MR }
\providecommand{\MRhref}[2]{%
  \href{http://www.ams.org/mathscinet-getitem?mr=#1}{#2}
}
\providecommand{\href}[2]{#2}


\begin{thebibliography}{GLO26}

\bibitem[Bou72]{Bour-CA}
Nicolas Bourbaki, \emph{Elements of mathematics, {C}ommutative algebra}, Hermann, Paris, 1972, Translated from the French (1961--1965).

\bibitem[EE26]{Elnme-factroids}
Jesse Elliott and Neil Epstein, \emph{Additive subgroups of a module that are saturated with respect to a subset of the ring}, The ideal theory and arithmetic of rings, monoids, and semigroups, Contemp. Math., vol. 836, Amer. Math. Soc., Providence, RI, 2026, pp.~195--231.

\bibitem[EG26a]{nmeGu-Wrecstructure}
Neil Epstein and Lorenzo Guerrieri, \emph{The algebra and geometry of homogeneous and linear reciprocal complements}, in preparation, 2026.

\bibitem[EG26b]{nmeGu-recompsurvey}
\bysame, \emph{An introduction to reciprocal complements}, {arXiv:}2512.20801 [math.AC], 2026.

\bibitem[EGL25]{nmeGuLo-poly}
Neil Epstein, Lorenzo Guerrieri, and K.~Alan Loper, \emph{The reciprocal complement of a polynomial ring in several variables over a field}, Pacific J. Math. \textbf{338} (2025), no.~2, 267--293.

\bibitem[Eps24a]{nme-Edom}
Neil Epstein, \emph{Egyptian integral domains}, Ric. Mat. \textbf{73} (2024), no.~5, 2901--2910.

\bibitem[Eps24b]{nme-ratfuns}
\bysame, \emph{Rational functions as sums of reciprocals of polynomials}, Amer. Math. Monthly \textbf{131} (2024), no.~9, 794--801.

\bibitem[Eps24c]{nme-Emult}
\bysame, \emph{Rings that are {E}gyptian with respect to a multiplicative set}, Comm. Algebra \textbf{52} (2024), no.~3, 1277--1282.

\bibitem[Eps25]{nme-Euclidean}
\bysame, \emph{The unit fractions from a {E}uclidean domain generate a {DVR}}, Ric. Mat. \textbf{74} (2025), no.~4, 2307--2313.

\bibitem[GLO26]{GLO-Egypt}
Lorenzo Guerrieri, K.~Alan Loper, and Greg Oman, \emph{From ancient {E}gyptian fractions to modern algebra}, J. Algebra Appl. \textbf{25} (2026), no.~8, Paper No. 2650078, 17 pp.

\bibitem[Gue25]{Gu-recomp}
Lorenzo Guerrieri, \emph{The reciprocal complements of classes of integral domains}, J. Algebra \textbf{682} (2025), 188--214.

\bibitem[Lan02]{La-algebra}
Serge Lang, \emph{Algebra}, third ed., Graduate Texts in Mathematics, vol. 211, Springer-Verlag, New York, 2002.

\bibitem[Mat86]{Mats}
Hideyuki Matsumura, \emph{Commutative ring theory}, Cambridge Studies in Advanced Mathematics, no.~8, Cambridge Univ. Press, Cambridge, 1986, Translated from the {Japanese} by {M.} {Reid}.

\bibitem[Spi26a]{Spi-recocurve}
Dario Spirito, \emph{The reciprocal complement of a curve}, Ann. Mat. Pura Appl. (4) \textbf{205} (2026), 683--688.

\bibitem[Spi26b]{Spi-recosurf}
\bysame, \emph{The reciprocal complement of a surface}, ar{X}iv:2604.19253 [math.{AC}], 2026.

\end{thebibliography}
\end{document}